\let\PrintedOriginalLabel\label
\let\PrintedOriginalRefstepcounter\refstepcounter
\AddToHook{package/hyperref/before}{\let\label\PrintedOriginalLabel\let\refstepcounter\PrintedOriginalRefstepcounter}
\documentclass[review=false,onefignum,onetabnum]{siamart220329} 

\usepackage{amsmath}
\usepackage{amssymb}
\usepackage[bmargin=2.5cm,lmargin=2.5cm,rmargin=3.5cm,tmargin=2.5cm,asymmetric]{geometry}
\usepackage{mathrsfs}
\usepackage{mathtools}
\allowdisplaybreaks[3]
\usepackage{amscd}
\usepackage[all]{xy}
\SelectTips{cm}{}
\usepackage{multirow}
\usepackage{enumitem}
\usepackage{hyperref}

\usepackage{tikz}
\tikzstyle{nodes1} = [circle, rounded corners, minimum width=1cm, minimum height=1cm,text centered, draw=black, fill=white!30]
\tikzstyle{arrow} = [thick,->,>=stealth]

\usepackage{xargs}                      
\usepackage{xcolor}  

\usepackage{algorithm}
\usepackage{algpseudocode}

\usepackage[colorinlistoftodos,prependcaption,textsize=tiny]{todonotes}
\newcommandx{\unsure}[2][1=]{\todo[linecolor=red,backgroundcolor=red!25,bordercolor=red,#1]{#2}}
\newcommandx{\change}[2][1=]{\todo[linecolor=blue,backgroundcolor=blue!25,bordercolor=blue,#1]{#2}}
\newcommandx{\info}[2][1=]{\todo[linecolor=OliveGreen,backgroundcolor=OliveGreen!25,bordercolor=OliveGreen,#1]{#2}}
\newcommandx{\improvement}[2][1=]{\todo[linecolor=Plum,backgroundcolor=Plum!25,bordercolor=Plum,#1]{#2}}
\newcommandx{\thiswillnotshow}[2][1=]{\todo[disable,#1]{#2}}

\newcommand{\tallopenbox}{\leavevmode
  \hbox to.6em{%
  \hfil\vrule
  \vbox to.65em{\hrule width.35em\vfil\hrule}%
  \vrule\hfil}}

\newcommand{\bdes}{\begin{description}}
	\newcommand{\edes}{\end{description}}
\newcommand{\bal}{\begin{align}
\displaystyle } \newcommand{\eal}{
\end{align}}
\newcommand{\bnum}{\begin{enumerate}}
	\newcommand{\enum}{\end{enumerate}}
\newcommand{\bit}{\begin{itemize}}
	\newcommand{\eit}{\end{itemize}}
\newcommand{\bea}{\begin{eqnarray}}
	\newcommand{\eea}{\end{eqnarray}}
\newcommand{\be}{\begin{equation}}
	\newcommand{\ee}{\end{equation}}
\newcommand{\baray}{\begin{array}}
	\newcommand{\earay}{\end{array}}
\newcommand{\bsry}{\begin{subarray}}
	\newcommand{\esry}{\end{subarray}}
\newcommand{\bca}{\begin{cases}}
	\newcommand{\eca}{\end{cases}}
\newcommand{\bcen}{\begin{center}}
	\newcommand{\ecen}{\end{center}}
\newcommand{\bbm}{\begin{bmatrix}}
	\newcommand{\ebm}{\end{bmatrix}}
\newcommand{\bmx}{\begin{matrix}}
	\newcommand{\emx}{\end{matrix}}
\newcommand{\bpm}{\begin{pmatrix}}
	\newcommand{\epm}{\end{pmatrix}}
\newcommand{\btab}{\begin{tabular}}
	\newcommand{\etab}{\end{tabular}}

\def\<#1,#2>{\langle #1,#2\rangle}
\def\<#1>{\langle #1\rangle}

\newtheorem{prop}[theorem]{Proposition}
\newtheorem{lem}[theorem]{Lemma}

\newtheorem{remark}[theorem]{Remark}

\makeatletter
\newcommand{\extp}{\@ifnextchar^\@extp{\@extp^{\,}}}

\def\@extp^#1{\mathop{\bigwedge\nolimits^{\!#1}}}
\makeatother

\renewcommand{\thesection}{\arabic{section}}
\renewcommand{\theequation}{\thesection.\arabic{equation}}
\numberwithin{equation}{section}

\begin{document}

\title{Nonlinear asymptotic stability of planar rarefaction waves for the two-dimensional shallow water equations modified by Darcy's law}

\author{
	Xin-Xiang Bian \thanks{School of Information and Mathematics, Yangtze University, (\email{bxx@yangtzeu.edu.cn})}
	\and Lingling Xie \thanks{Academy of Mathematics and Systems Sciences, Chinese Academy of Sciences, (\email{linglingxie@amss.ac.cn})}
}

\maketitle

\begin{abstract}
	This paper investigates the time-asymptotic stability of planar
	rarefaction waves for a two-dimensional shallow water model in an
	infinite cylinder. We prove the existence and uniqueness of a
	global-in-time solution that converges to the planar rarefaction
	wave in the $L^\infty$ norm as time tends to infinity, provided
	that the initial perturbation and the wave strength are sufficiently
	small.A key ingredient is a coordinate shift centered on the average 
	far-field velocity, which reveals a favorable structure in the 
	higher-order nonlinear terms.
	This structure allows us to overcome a major difficulty
	arising from the nonlinear higher-order coupling due to Darcy's law
	and the flux function, thereby closing the energy
	argument. The stability analysis is further supported 
	by two complementary mechanisms:
	the subcharacteristic condition derived from the
	Chapman-Enskog expansion and the transverse
	dissipation induced by Darcy's law, which control
	the wave propagation in the downslope and
	transverse directions, respectively.
\end{abstract}



\section{Introduction}

We consider the flow of an incompressible fluid over a uniformly inclined
plane. 
Under the shallow-water approximation, the flow is governed by the following 
two-dimensional system:
\begin{subequations}\label{SW}
	\begin{align}
		\displaystyle &h_t+(hu)_x+(hv)_y=0, \label{SW:h}\\[2mm]
		\displaystyle &(hu)_t+\left(hu^2+\dfrac{1}{2} g\cos\alpha\,h^2\right)_x+(huv)_y=-c_fu+g\sin\alpha\,h, \label{SW:u}\\[2mm]
		\displaystyle &(hv)_t+(huv)_x+\left(hv^2+\dfrac{1}{2} g\cos\alpha\,h^2\right)_y=-c_fv, \label{SW:v}
	\end{align}
\end{subequations}
for $t\ge0$ and $(x,y)\in\Omega:=\mathbb{R}\times\mathbb{T}$.
Here, $h$ denotes the water depth measured in the
direction normal to the bottom, and $u,v$ are 
the depth-averaged velocity components in
the downslope and transverse directions.
Here $g>0$ is the gravitational acceleration, $0<\alpha<\pi/2$ is the
inclination 
angle of the bottom, and $c_f>0$ is the linear friction coefficient.

The system \eqref{SW} is derived from the three-dimensional 
incompressible Euler equations under the shallow-water and 
hydrostatic approximations, together with the assumption of 
a depth-uniform velocity profile and a phenomenological 
closure for the bottom friction.
We take the $x$-axis along the downslope direction and
the $y$-axis along the transverse direction, both
parallel to the inclined bottom. The tangential
component of gravity gives rise to the source term
$g\sin\alpha\,h$ in the downslope momentum equation
\eqref{SW:u}, while its normal component
is balanced by the hydrostatic pressure gradient,
yielding the pressure contribution $\frac{1}{2}g\cos\alpha\,h^2$
in the momentum flux. Consequently, gravity
does not appear explicitly in the transverse momentum
equation \eqref{SW:v}. The friction term
$-c_f(u,v)$ models the bottom friction originating
from tangential stresses generated by the boundary layer
near the bottom through a simplified linear
approximation. Further details of the derivation can
be found in Appendix A (see also
\cite{Brutsaert05,Stoker57,Vreugdenhil94,Whitham74}).

Mathematically, \eqref{SW} is a system of hyperbolic 
balance laws. This structure motivates us to study 
its wave dynamics within the framework of the theory 
of nonlinear hyperbolic conservation laws.
The theory of nonlinear hyperbolic conservation laws
was pioneered by Lax \cite{Lax57}, who established
a fundamental framework for the analysis of the
Riemann problem and nonlinear wave propagation.
Liu subsequently developed the Riemann-problem theory 
for general systems of conservation laws \cite{Liu75} 
and established fundamental results on their linear 
and nonlinear large-time behavior \cite{Liu77}.

In addition to its hyperbolic character, the system \eqref{SW} 
possesses a damping mechanism in the transverse momentum equation. 
Such damping plays an essential role in the large-time dynamics 
of hyperbolic balance laws.
In the large-time regime, the balance between the damping force 
and the pressure gradient is often described by Darcy's law. 
This balance explains how the interaction between hyperbolic 
propagation and friction may generate an effective diffusive behavior.
Hsiao and Liu \cite{Hsiao92} rigorously established this phenomenon 
by proving convergence toward nonlinear diffusion waves for one-dimensional 
damped hyperbolic systems. Later works obtained refined decay rates 
and asymptotic profiles, and treated broader classes of 
damping mechanisms \cite{Mei10,Nishihara96,Nishihara00,Zhao01}.

Motivated by this asymptotic balance, we impose Darcy's law 
in the transverse momentum equation and obtain the following 
modified shallow-water system (see also \cite{Ha02}):
\begin{align*}
	\begin{array}{l}
		\displaystyle h_t+(hu)_x+(hv)_y=0,\\[2mm]
		\displaystyle (hu)_t+\left(hu^2+\dfrac{1}{2} g\cos\alpha\, h^2\right)_x +(huv)_y=-c_fu+g\sin\alpha\, h,\\[3mm]
		\displaystyle \left(\dfrac{1}{2} g\cos\alpha\, h^2\right)_y=-c_fv,
	\end{array}
\end{align*}
which is equivalent to the following partially dissipative 
system with positive transverse diffusion:
\begin{align} \label{MSW}
	\begin{array}{l}
		\displaystyle h_t + (hu)_x = \dfrac{g\cos\alpha}{3c_f}(h^3)_{yy},\\[2mm]
		\displaystyle (hu)_t + \left(hu^2+\dfrac{1}{2}g\cos\alpha\,h^2\right)_x = \dfrac{g\cos\alpha}{2c_f} (hu(h^2)_y)_y-c_fu+g\sin\alpha\,h.
	\end{array}
\end{align}
The purpose of this paper is to establish the time-asymptotic 
stability of planar rarefaction waves for \eqref{MSW} in the 
infinite cylinder $\Omega=\mathbb{R}\times\mathbb{T}$, 
where $\mathbb{T}:=\mathbb{R}/\mathbb{Z}$ is the one-dimensional unit flat
torus.
The initial data are prescribed by
\begin{align} \label{ID}
	\begin{array}{l}
		\displaystyle (h,u)(t=0,x,y)=(h_0,u_0)(x,y)\to (h_\pm,u_\pm), \qquad \text{as}\quad x\to\pm\infty,
	\end{array}
\end{align}
where the far-field states satisfy the equilibrium
conditions
\begin{align} \label{ES}
	\displaystyle u_\pm=\frac{g\sin\alpha}{c_f}h_\pm, \qquad 0<h_-<h_+.
\end{align}
The equilibrium relations in \eqref{ES} ensure that 
the far-field states are stationary for the relaxation source. 
The condition $h_-<h_+$ selects the expanding characteristic family 
of the associated equilibrium equation and hence determines 
the rarefaction-wave configuration.

Although Darcy's law has been imposed in the transverse
momentum equation, the resulting system \eqref{MSW}
retains a relaxation structure in the downslope momentum
equation. The stability of relaxation systems 
is closely tied to the characteristic structure 
and dissipative properties of the associated 
equilibrium system. In particular, the
subcharacteristic condition plays a fundamental role
in characterizing the stability and dissipative structure
of relaxation systems. This condition can be derived
from the Chapman-Enskog expansion
and requires the characteristic speeds of the equilibrium
system to interlace with those of the full relaxation
system. The subcharacteristic condition can be traced 
to Whitham's stability criterion \cite{Whitham74} 
and was developed further by Liu \cite{Liu87}; 
see also Mascia's review \cite{Mascia15}. 
Subsequent contributions by Chen et al. \cite{Chen94}, 
Bouchut \cite{Bouchut04}, and Solem et al. \cite{Solem15} 
clarified its relations to entropy structures, 
Chapman--Enskog dissipation, and linear stability. 
For the present model \eqref{MSW},
the subcharacteristic condition similarly guarantees
the dissipativity of the Chapman-Enskog correction
associated with the downslope relaxation, thereby
providing an essential structural property for the
stability analysis of planar rarefaction waves.

To identify the dissipative effect generated 
by the relaxation mechanism, we perform a Chapman-Enskog 
expansion of \eqref{MSW}. The resulting scalar equation is (see Appendix B)
\begin{align} \label{SW-CE}
	\begin{array}{l}
		\displaystyle h_t+\left(\dfrac{g\sin\alpha}{c_f}h^2\right)_x =\left\{ \left( \dfrac{g\cos\alpha}{3c_f} -\dfrac{g^2\sin^2\alpha}{3c_f^3}h \right)(h^3)_x \right\}_x +\dfrac{g\cos\alpha}{3c_f}(h^3)_{yy}.
	\end{array}
\end{align}
The positivity of the effective longitudinal diffusion coefficient 
is necessary for the parabolicity of the Chapman-Enskog approximation 
and leads to the subcharacteristic condition
\begin{align} \label{SC}
	\displaystyle h<\frac{c_f^2\cos\alpha}{g\sin^2\alpha},
\end{align}
which ensures positive effective diffusion in the downslope
direction, complementing the transverse dissipation
inherent in \eqref{MSW}.

We now turn to planar rarefaction waves, which arise 
by extending a one-dimensional rarefaction profile uniformly 
in the transverse direction. They describe the expansion 
of characteristic fields and provide the reference waves 
for our stability analysis. The stability of 
planar rarefaction waves has been studied extensively 
for viscous conservation laws \cite{Nishikawa00,Xin90} 
and the compressible Navier--Stokes equations \cite{Li18,Li18-2}. 
Related results are also available for 
the compressible Euler equations \cite{Chen07}. 
By contrast, fewer works address hyperbolic systems 
in which relaxation and damping act simultaneously; 
see, for example, \cite{Luo97,Zhao00,Zhao01,Zou12}.

We establish the time-asymptotic stability of 
planar rarefaction waves for the modified system \eqref{MSW} 
under the strict subcharacteristic condition \eqref{SC}. 
The analysis takes place in the infinite cylinder 
and must account for the different dissipative structures 
in the two spatial directions. As discussed above, the
present model incorporates two distinct mechanisms
associated with dissipation in different spatial
directions. In the transverse direction, Darcy's law
introduces genuine dissipation into the system,
whereas in the downslope direction, the subcharacteristic
condition ensures the dissipativity
of the first-order Chapman-Enskog correction.
However, this latter dissipative effect is only
reflected at the level of the first-order approximation
and does not imply that the modified shallow water system
possesses a fully parabolic structure. Consequently,
the two directions exhibit fundamentally different
dissipative properties, and the wave dynamics require
a careful direction-dependent analysis. This anisotropic
structure considerably complicates the stability
analysis of planar rarefaction waves and gives rise
to several new difficulties:
\\[-1ex]

\noindent $\bullet\quad$ \hangindent=2em
The first difficulty is to derive a new perturbation 
equation that exploits the anisotropic structure of 
the perturbation system \eqref{PO}. The standard energy 
method applied directly to the original perturbation 
system does not simultaneously control the directional 
transport terms and the lower-order terms generated by relaxation. 
The key observation is that the characteristic propagation of 
the planar profile is confined to the downslope direction. 
We therefore use the depth equation to eliminate the longitudinal 
velocity derivative and combine the resulting relation 
with the momentum equation. This yields the scalar equation \eqref{HO}, 
whose leading terms are expressed in terms of the depth perturbation. 
Although the resulting identity is lengthy, its velocity-dependent 
nonlinear terms have a favorable higher-order structure and can 
be handled by the velocity estimates established later.
\\[-1ex]

\noindent $\bullet\quad$ \hangindent=2em
The main obstruction occurs in the highest-order term 
on the left-hand side of \eqref{HO}. Integration by parts 
alone does not remove its unfavorable principal contribution, 
so the standard energy estimates do not close. 
We overcome this difficulty by exploiting the nonlinear 
structure of the highest-order terms. In particular, 
the constant shift \eqref{CS}, centered at the 
average far-field velocity, produces a term that cancels 
the principal part of the problematic contribution. 
The remaining terms then carry sufficiently small coefficients 
and can be absorbed by the dissipative terms in the energy estimates.
\\[-1ex]

\noindent $\bullet\quad$ \hangindent=2em
Finally, we establish two Sobolev inequalities in the infinite
cylinder, providing crucial control of the $L^4$ and $L^\infty$
norms in the subsequent stability analysis. Unlike the Sobolev
inequalities on the whole space, which generally take simpler
forms (see Nirenberg \cite{Nirenberg59}), those on bounded domains
typically involve additional lower-order interpolation term (see Nirenberg
\cite{Nirenberg66}), which can be eliminated under suitable
conditions, such as a zero-mean condition or homogeneous boundary
conditions (see Ladyzhenskaya \cite[Chapter 2, Section 2]
{Ladyzhenskaya68}). The infinite cylinder combines 
features of both settings, with
the whole-space structure in the longitudinal direction and the
periodic bounded-domain structure in the transverse direction.
However, the absence of a zero-mean condition in the periodic
direction in our setting allows the function to have a nonzero average,
thereby
giving rise to additional lower-order interpolation terms in the
corresponding
$L^4$ norms. We emphasize that the above discussion 
concerns the $L^4$ norms. In contrast, the Sobolev inequality 
for the $L^\infty$ norm in the infinite cylinder 
coincides with its whole-space counterpart. Following the
approach of Ladyzhenskaya \cite[Chapter 1, Section 1]{Ladyzhenskaya69},
we derive the desired $L^4$ and $L^\infty$ norms
(see Appendix C). We also note that, by adapting the approach of
Nirenberg \cite{Nirenberg59}, one can obtain more general Sobolev
inequalities involving the $L^p$ norms for $1\leq p<\infty$.
\\[-1ex] 

To state our main result, we first recall the planar rarefaction 
wave for the modified shallow water model \eqref{MSW}, 
which is constructed from the following equilibrium Riemann problem:
\begin{align} \label{BE}
	\left\{ \begin{array}{l}
		\displaystyle h_t+\left(\dfrac{g\sin\alpha}{c_f}h^2\right)_x=0,\\[2mm]
		\displaystyle h(t=0,x)=h^r_0(x)=\left\{ \begin{array}{l}
			\displaystyle h_-,\quad x<0,\\[2mm]
			\displaystyle h_+,\quad x>0.
		\end{array} \right.
	\end{array} \right.
\end{align}
When $h_-<h_+$, the Riemann problem \eqref{BE}
admits a centered rarefaction wave solution
$h^r(\frac{x}{t})$ given by
\begin{align} \label{RW}
	 h^r(\frac{x}{t})=\left\{
	\begin{array}{cl}
		\displaystyle h_-, & \dfrac{x}{t}< \dfrac{2g\sin\alpha\,h_-}{c_f},\\[2mm]
		\displaystyle \dfrac{c_f}{2g\sin\alpha} \dfrac{x}{t}, & \dfrac{2g\sin\alpha\,h_-}{c_f}\leq \dfrac{x}{t} \leq \dfrac{2g\sin\alpha\,h_+}{c_f},\\[3mm]
		\displaystyle h_+, & \dfrac{x}{t}> \dfrac{2g\sin\alpha\,h_+}{c_f}.
	\end{array} \right.
\end{align}
Then the planar rarefaction wave to the modified two-dimensional shallow
water
model \eqref{MSW} is defined by
\begin{align} \label{Riemann}
	(h^r,u^r)(\frac{x}{t}):=\left(h^r,\frac{g\sin\alpha}{c_f}h^r\right)(\frac{x}{t}).
\end{align}
with $h^r(\frac{x}{t})$ being the one-dimensional rarefaction wave 
\eqref{RW}.
We now state the main result.
\\ 

\begin{theorem}\label{thm:main}
	Let $(h^r,u^r)(\frac{x}{t})$ be the planar rarefaction wave 
	defined in \eqref{Riemann}. For a fixed equilibrium state 
	$(h_+,u_+)$ satisfying the strict subcharacteristic condition 
	\eqref{SC} at $h=h_+$, there exists a positive constant 
	$\delta_0$ such that if the end states satisfy \eqref{ES} and
	\begin{align} \label{MS}
		\begin{array}{l}
			\displaystyle \|(h_0-h_0^r,u_0-u_0^r)\|_{L^2(\Omega)}
			+\|(\nabla h_0, \nabla u_0)\|_{H^2(\Omega)}
			+\|\nabla^2\partial_y^2h_0\|_{L^2(\Omega)}
			+\delta\leq\delta_0,
		\end{array}
	\end{align}
	where $\delta=h_+-h_-$ and 
	$u_0^r=\frac{g\sin\alpha}{c_f}h_0^r$, 
	then the initial value problem 
	\eqref{MSW}-\eqref{ID} admits a unique global 
	classical solution $(h,u)$ with $h\geq h_-/2$, satisfying
	\begin{align} \label{MR}
		\left\{
		\begin{array}{l}
			\displaystyle (h-h^r,\,u-u^r)\in C(0,\,+\infty;\,L^2(\Omega)),\\[2mm]
			\displaystyle (\nabla h,\,\nabla u)\in C([0,\,+\infty);\,H^2(\Omega)),\\[2mm]
			\displaystyle \nabla^2\partial_y^2h\in C([0,\,+\infty);\,L^2(\Omega)),\\[2mm]
			\displaystyle \nabla^3\partial_yh,\ \nabla^3u\in L^2(0,\,+\infty;\,L^2(\Omega)).
		\end{array}\right.
	\end{align}
	Moreover, the time-asymptotic stability of the planar 
	rarefaction wave holds:
	\begin{align} \label{MC}
		\displaystyle \lim_{t\to+\infty}\sup_{(x,y)\in\Omega}
		\left|(h,u)(t,x,y)-(h^r,u^r)(\frac{x}{t})\right|=0.
	\end{align}
\end{theorem}

\begin{remark}
	This result establishes the nonlinear stability of planar rarefaction 
	waves for the modified shallow water model \eqref{MSW}, 
	provided that both the initial perturbation and the wave strength 
	are sufficiently small. An interesting problem for future research 
	is to investigate the stability of planar rarefaction waves for the 
	original shallow water model \eqref{SW}. In this case, 
	the transverse dissipation provided by the damping term is no longer 
	directly available; rather, the characteristic propagation in the 
	transverse direction must be taken into account.
\end{remark}
\hspace*{\fill}

\begin{remark}
	The smallness assumption on the wave strength is closely
	related to the coordinate shift \eqref{CS}.
	This restriction may be removed in the original coordinates
	by exploiting the uniform coercivity of the longitudinal
	quadratic forms under the strict subcharacteristic condition.
	For the transverse transport terms, following the idea of
	\cite[Lemma 2.1]{Matsumura92}, one may absorb the lower-order
	errors with non-small coefficients into the dissipation
	at the next derivative level, while canceling the
	highest-order mixed terms through an additional weighted
	transverse derivative estimate.
	Combined with the smallness of the initial perturbation
	and the derivatives of a sufficiently spread smooth profile,
	this approach may close the a priori estimates without
	imposing smallness on the wave strength.
	The present paper, however, retains the
	small-wave-strength framework.
\end{remark}
\hspace*{\fill}

The rest of the paper is arranged as follows. 
Section 2 presents the properties of the smooth planar rarefaction wave. 
Section 3 derives the perturbation equations and proves Theorem
\ref{thm:main} 
using the continuation argument. Section 4 establishes the a priori
estimates. 
The derivation of the model, the Chapman-Enskog expansion, 
the Sobolev inequalities, and the local existence argument 
are provided in the appendices.
\\ 

\noindent$\textbf{Notation.}$
In this paper, several positive generic constants are denoted by $C$ if
there is no risk of confusion. For $1\le p\le \infty$, denote
$L^p:=L^p(\Omega)$, and use the notation $\|\cdot\|:=\|\cdot\|_{L^2}$.
For a nonnegative integer $m$, denote the $m$th-order Sobolev space
$H^m(\Omega)$ in the $L^2$ sense with the norm $\|\cdot\|_m:=\|\cdot\|_{H^m(\Omega)}$. 
\\ 

\section{Preliminaries}\label{sec:P}

\subsection{Smooth approximate rarefaction waves}

Following Matsumura and Nishihara \cite{Matsumura86}, 
we construct a smooth approximation $(h^{\gamma},u^{\gamma})(t, x)$ 
to the planar rarefaction wave $(h^r,u^r)(\frac{x}{t})$ by setting
\begin{align} \label{SP}
	\displaystyle u^{\gamma}(t,x)=\frac{g\sin\alpha}{c_f}h^{\gamma}(t,x),
    \qquad \delta=h_+-h_-,
\end{align}
where $h^{\gamma}$ satisfies the following equation:
\begin{align} \label{PB}
	\left\{
	\begin{array}{l}
        \displaystyle h_t^{\gamma}+\left(\frac{g\sin\alpha}{c_f}(h^{\gamma})^2\right)_x=0,\\[4mm]
        \displaystyle h^{\gamma}(t=0,x)=h^\gamma_0(x)=\frac{h_++h_-}{2}+\frac{h_+-h_-}{2}\tanh x.
    \end{array}\right.
\end{align}
We collect the properties of the smooth wave that will be used later.
\\ 

\begin{lem} \label{lem:SP}
    Let $0<h_-<h_+$. Then the smooth profile defined by 
	\eqref{SP}-\eqref{PB} 
	satisfies $h_-<h^{\gamma}(t,x)<h_+$ and $h_x^{\gamma}>0$. 
	For $1\leq p\leq\infty$, $t>0$, 
	and each fixed integer $j\geq2$, we have
    \begin{align} \label{hgD}
    	\begin{array}{l}
            \displaystyle \|h_x^{\gamma}\|_{L^p(\mathbb R)}\leq C\min\{\delta,\delta^{1/p}t^{-1+1/p}\},\\[2mm]
            \displaystyle \|\partial_x^j h^{\gamma}\|_{L^p(\mathbb R)}\leq C \min\{\delta,t^{-1}\},\\[2mm]
            \displaystyle |\partial_x^j h^{\gamma}|\leq C h_x^{\gamma}.
        \end{array}
    \end{align}
    Moreover,
    \begin{align} \label{PC}
    	\displaystyle \lim_{t\to\infty}\sup_{x\in\mathbb R}|h^{\gamma}(t,x)-h^r(\frac{x}{t})|=0.
    \end{align}
\end{lem}

For later use, the above estimates give
\begin{align} \label{hgI}
	\begin{array}{ll}
        \displaystyle \int_0^\infty\|h_x^{\gamma}\|_{L^3(\mathbb R)}^3\,dt\leq C\delta^2,
        &\displaystyle \int_0^\infty\|h_x^{\gamma}\|_{L^4(\mathbb R)}^4\,dt\leq C\delta^3,\\[4mm]
        \displaystyle \int_0^\infty\|h_{xx}^{\gamma}\|_{L^1(\mathbb R)}^{4/3}\,dt\leq C\delta^{1/3},
        &\displaystyle \int_0^\infty\|h_{xx}^{\gamma}\|_{L^2(\mathbb R)}^2\,dt\leq C\delta.
    \end{array}
\end{align}
Indeed, each integral is estimated by splitting the time interval 
at $t=\delta^{-1}$ and using the two bounds in the minimum in \eqref{hgD}.
\\

\section{Perturbation equations and the proof of the main theorem} \label{sec:P2}

\subsection{Perturbation equations and the moving coordinate}
\hspace*{\fill}\\ 

The modified shallow water system \eqref{MSW} gives
\begin{align} \label{PS}
	\left\{ \begin{array}{l}
		\displaystyle h_t+(hu)_x=\frac{g\cos\alpha}{3c_f}(h^3)_{yy},\\[2mm]
		\displaystyle u_t+uu_x+g\cos\alpha\,h_x=\frac{g\cos\alpha}{2c_f}(h^2)_yu_y-\frac{c_f}{h}u+g\sin\alpha.
	\end{array} \right.
\end{align}
Define the perturbation $H:=h-h^{\gamma}$ and $U:=u-u^{\gamma}$, 
where $(h^\gamma, u^\gamma)$ satisfies 
\eqref{SP}-\eqref{PB}.
Then it yields the perturbation system
\begin{align} \label{PO}
	\left\{ \begin{array}{l}
		\displaystyle H_t+(hU+Hu^{\gamma})_x=\frac{g\cos\alpha}{3c_f}(h^3)_{yy},\\[2mm]
		\displaystyle U_t+\left(u^{\gamma} U+\frac{U^2}{2}+g\cos\alpha\,H\right)_x=\frac{g\cos\alpha}{2c_f}(h^2)_yU_y-\frac{c_f}{h}U+\frac{g\sin\alpha}{h}H+F,
	\end{array} \right.
\end{align}
with the initial data 
\begin{align*}
	(H,U)(t=0,x,y)=(H_0,U_0)(x,y)=(h_0,u_0)(x,y)-(h^\gamma_0,u^\gamma_0)(x),
\end{align*}
and $F$ is represented as 
\begin{align} \label{F}
	\displaystyle F=-u_t^{\gamma}-\frac12\big((u^{\gamma})^2\big)_x-g\cos\alpha\,h_x^{\gamma}=\left[\left(\frac{g\sin\alpha}{c_f}\right)^2h^{\gamma}-g\cos\alpha\right]h_x^{\gamma}.
\end{align}
In particular, $F<0$ under the strict subcharacteristic condition. 
Notice that $F$ is independent of $y$, but its spatial derivatives 
cannot be omitted in the perturbation estimates.

We next obtain a second-order equation for $H$. The first equation 
in \eqref{PO} gives
\begin{align} \label{HIO}
	\displaystyle (hU)_x=\frac{g\cos\alpha}{3c_f}(h^3)_{yy}-H_t-(Hu^{\gamma})_x.
\end{align}
Multiplying the second equation in \eqref{PO} by $h$ 
and differentiating with respect to $x$, 
and multiplying that equation by $h_x$, yields respectively
\begin{align*}
	\displaystyle &(hU)_{tx}-(h_tU)_x+[hu_x^{\gamma} U+huU_x+g\cos\alpha\,hH_x]_x\\[2mm]
	\displaystyle &=\frac{g\cos\alpha}{2c_f}[h(h^2)_yU_y]_x-c_fU_x+g\sin\alpha\,H_x+(hF)_x, 
\end{align*}
and 
\begin{align*}
	\displaystyle &h_xU_t+h_xu_x^{\gamma} U+h_xuU_x+g\cos\alpha\,h_xH_x\\[2mm]
	\displaystyle &=\frac{g\cos\alpha}{2c_f}h_x(h^2)_yU_y-\frac{c_fh_x}{h}U+\frac{g\sin\alpha\,h_x}{h}H+h_xF.
\end{align*}
Add the two identities and use $huU_x=u(hU)_x-h_xuU$. The friction terms
combine into $-c_f(hU)_x/h$, so that \eqref{HIO} can be substituted without
differentiating $U$ again. The terms linear in $H$ simplify according to
\begin{align*}
	\displaystyle \frac{c_f}{h}(Hu^{\gamma})_x+g\sin\alpha\,H_x+\frac{g\sin\alpha}{h}h_xH=2g\sin\alpha\,H_x+\frac{2g\sin\alpha}{h}h_x^{\gamma} H.
\end{align*}
After collecting the remaining terms, we obtain
\begin{align} \label{HO}
	\begin{array}{l}
		\displaystyle H_{tt}+\frac{c_f}{h}H_t+\frac{2g\sin\alpha}{h}h_x^{\gamma} H+2g\sin\alpha\,H_x+2u^{\gamma} H_{tx}+\big[((u^{\gamma})^2-g\cos\alpha\,h^{\gamma})H_x\big]_x\\[2mm]
		\displaystyle \quad-\frac{g\cos\alpha}{3h}(h^3)_{yy}-\frac{g\cos\alpha}{3c_f}(h^3)_{yyt}-\frac{g\cos\alpha}{3c_f}\big[(h^3)_{yy}u\big]_x\\[2mm]
		\displaystyle =\big[-H_xu^{\gamma} U-Hu_x^{\gamma} u-h_xuU+hu_x^{\gamma} U+g\cos\alpha\,HH_x-h_tU-H_tU\big]_x\\[2mm]
		\displaystyle \quad+\left[-u_t^{\gamma} H_x-2u_x^{\gamma} H_t-u_{xt}^{\gamma} H+h_xU_t+h_xu_x^{\gamma} U+h_xuU_x+g\cos\alpha\,h_xH_x\right]\\[2mm]
		\displaystyle \quad-\left[\frac{g\cos\alpha}{2c_f}(h(h^2)_yU_y)_x+\frac{g\cos\alpha}{2c_f}(h^2)_yU_yh_x\right]-\left[(hF)_x+h_xF\right].
	\end{array}
\end{align}
The addition of the $h_x$ multiple of the momentum equation is essential
because the relaxation contribution can then be expressed entirely through
\eqref{HIO}.

We now use the moving coordinate $x-\lambda_0t$, where
\begin{align} \label{CS}
	\displaystyle \lambda_0=\frac{u_++u_-}{2}=\frac{g\sin\alpha}{2c_f}(h_++h_-).
\end{align}
We retain the same letters for the functions in the new coordinate. Thus an
original time derivative becomes $\partial_t-\lambda_0\partial_x$, and
\begin{align} \label{PS2}
	\displaystyle h_t^{\gamma}+\left(\frac{2g\sin\alpha}{c_f}h^{\gamma}-\lambda_0\right)h_x^{\gamma}=0,\qquad |u^{\gamma}-\lambda_0|\leq\frac{g\sin\alpha}{2c_f}\delta.
\end{align}
In these coordinates, \eqref{PO} becomes
\begin{align} \label{PC2}
	\left\{ \begin{array}{l}
		\displaystyle H_t-\lambda_0H_x+(hU+Hu^{\gamma})_x=\frac{g\cos\alpha}{3c_f}(h^3)_{yy},\\[2mm]
		\displaystyle U_t-\lambda_0U_x+\left(u^{\gamma} U+\frac{U^2}{2}+g\cos\alpha\,H\right)_x=\frac{g\cos\alpha}{2c_f}(h^2)_yU_y-\frac{c_f}{h}U+\frac{g\sin\alpha}{h}H+F.
	\end{array} \right.
\end{align}
The scalar equation \eqref{HO} takes the form
\begin{align} \label{HC}
	\begin{array}{l}
		\displaystyle H_{tt}+\frac{c_f}{h}H_t+\frac{2g\sin\alpha}{h}h_x^{\gamma} H+\big(2g\sin\alpha-\frac{c_f\lambda_0}{h}\big)H_x+2(u^{\gamma}-\lambda_0)H_{tx}\\[2mm]
		\displaystyle \quad-\big[(g\cos\alpha\,h^{\gamma}-(u^{\gamma}-\lambda_0)^2)H_x\big]_x-\frac{g\cos\alpha}{3h}(h^3)_{yy}-\frac{g\cos\alpha}{3c_f}(h^3)_{yyt}\\[2mm]
		\displaystyle \quad-\frac{g\cos\alpha}{3c_f}\big[(h^3)_{yy}(u-\lambda_0)\big]_x\\[2mm]
		\displaystyle =\big[-H_xu^{\gamma} U-Hu_x^{\gamma} u-h_xuU+hu_x^{\gamma} U+g\cos\alpha\,HH_x-2(H_t-\lambda_0H_x)U+\frac{2g\sin\alpha}{c_f}h^{\gamma} h_x^{\gamma} U\big]_x\\[2mm]
		\displaystyle \quad+\big[-2\lambda_0u_x^{\gamma} H_x-(u_t^{\gamma}-\lambda_0u_x^{\gamma})H_x-2u_x^{\gamma}(H_t-\lambda_0H_x)-(u_{xt}^{\gamma}-\lambda_0u_{xx}^{\gamma})H+h_x(U_t-\lambda_0U_x)\\[2mm]
		\displaystyle \qquad\quad+h_xu_x^{\gamma} U+h_xuU_x+g\cos\alpha\,h_xH_x\big]\\[2mm]
		\displaystyle \quad-\left[\frac{g\cos\alpha}{2c_f}(h(h^2)_yU_y)_x+\frac{g\cos\alpha}{2c_f}(h^2)_yU_yh_x\right]-[(hF)_x+h_xF].
	\end{array}
\end{align}
The two terms $-(h_t-\lambda_0h_x)U-(H_t-\lambda_0H_x)U$ have been combined
by means of \eqref{PS2}. 
The first equation in \eqref{PC2} also provides the useful identity
\begin{align} \label{UxR}
	\displaystyle U_x=\frac1h\left[-H_t+(\lambda_0-u^{\gamma})H_x-u_x^{\gamma} H-h_xU+\frac{g\cos\alpha}{3c_f}(h^3)_{yy}\right].
\end{align}
\hspace*{\fill}

\subsection{Local existence and a priori estimates}
\hspace*{\fill}\\

\begin{prop}[Local existence]\label{prop:L}
	Assume that $\inf_{(x,y)\in\Omega}h_0(x,y)>0$ and 
	that the initial perturbation satisfies
	\begin{align*}
		\displaystyle (H_0,U_0)\in H^3(\Omega),\qquad \nabla^2\partial_{y}^2H_0\in L^2(\Omega).
	\end{align*}
	Then there exists $T>0$ such that the Cauchy problem 
	\eqref{PC2} has a unique solution on $[0,T]$ with the regularity
	\begin{align} \label{LS}
		\begin{array}{l}
			\displaystyle (H,U)\in C([0,T];H^3(\Omega)),\qquad (H_t,U_t)\in C([0,T];H^2(\Omega)),\\[2mm]
			\displaystyle H_{yy}\in C([0,T];H^2(\Omega)),\qquad H_y\in L^2(0,T;H^3(\Omega)),\qquad H_{ty}\in L^2(0,T;H^2(\Omega)).
		\end{array}
	\end{align}
\end{prop}
\hspace*{\fill}

\begin{remark}[Continuation criterion]\label{rem:cont}
	The initial values of $H_t$ and $U_t$ are determined by \eqref{PC2}. 
	Moreover, the solution can be continued beyond any finite time $T>0$,
	provided that
	\begin{align*}
		\displaystyle \sup_{0\leq t\leq T}\left(\|(H,U)\|_3+\|\nabla^2H_{yy}\|\right)<+\infty
	\end{align*}
	and
	\begin{align*}
		\displaystyle \inf_{(t,x,y)\in[0,T]\times\Omega}h(t,x,y)>0.
	\end{align*}
	The proof of local existence and the continuation criterion 
	is given in Appendix D.
\end{remark}
\hspace*{\fill}

We now turn to the uniform a priori estimates. 
In view of Proposition \ref{prop:L}, we consider 
a local solution of \eqref{PC2} on a time interval $[0,T]$ 
and assume that it satisfies the following a prior assumption
\begin{align} \label{APA} 
	\displaystyle \sup_{0\leq t\leq T}\left(\|(H,U)\|_3+\|\nabla^2H_{yy}\|\right)\leq\epsilon.
\end{align}
Here $\epsilon>0$ is a sufficiently small constant to be fixed below. 
The Sobolev inequalities \eqref{SL2} imply
\begin{align} \label{HU-inf}
	\|(H,U)\|_{L^\infty}+\|(\nabla H,\nabla U)\|_{L^\infty}+\|\nabla H_y\|_{L^\infty}\leq C\epsilon,
\end{align} 
Together with the strict subcharacteristic condition \eqref{SC} at the end
states, 
these bounds ensure that $h$ remains uniformly positive. 
Moreover, since $h_y=H_y$ and $\|F\|_2\leq C\delta$ by 
\eqref{F} and \eqref{hgD}, the perturbation equations \eqref{PC2} yield
\begin{align} \label{TD} 
	\begin{array}{l}
		\displaystyle \|H_t\|_2=\left\|\lambda_0H_x-(hU+Hu^{\gamma})_x+\frac{g\cos\alpha}{c_f}(2hH_y^2+h^2H_{yy})\right\|_2\\[2mm]
		\displaystyle \qquad\quad\leq C\left(\|(H,U)\|_3+\|\nabla^2H_{yy}\|\right)\leq C\epsilon,\\[2mm]
		\displaystyle \|U_t\|_2=\Big\|\lambda_0U_x-\left(u^{\gamma}U+\frac{U^2}{2}+g\cos\alpha H\right)_x\\[2mm]
		\displaystyle \qquad\qquad\qquad+\frac{g\cos\alpha}{c_f}hH_yU_y-\frac{c_f}{h}U+\frac{g\sin\alpha}{h}H+F\Big\|_2\\[2mm]
		\displaystyle \qquad\quad\leq C\big(\|(H,U)\|_3+\delta\big)\leq C(\epsilon+\delta).
	\end{array}
\end{align}
Here $\delta$ is the wave strength defined in \eqref{SP}.
The proof of Theorem \ref{thm:main} will be based on the 
following time-uniform a priori estimate.
\\

\begin{prop}[The time-uniform a priori estimate]\label{prop:A}
	Suppose that the shifted perturbation system \eqref{PC2} admits a
	solution
	$(H,\, U)$ satisfying \eqref{LS} for some $T>0$. 
	Then there exist positive constants $\epsilon_1$ and $C$ independent of
	$T$ 
	such that if $\delta,\epsilon\leq\epsilon_1$, it follows that 
	\begin{align} \label{AE}
		\begin{array}{l}
			\displaystyle \sup_{0\leq t\leq T}\left(\|(H,U)\|_3^2+\|(H_t,U_t)\|_2^2+\|\nabla^2H_{yy}\|^2\right)\\[2mm]
			\displaystyle \quad+\int_0^T\left(\|\sqrt{h_x^{\gamma}}(H,U)\|^2+\|(\nabla H,\nabla U)\|_2^2+\|(H_t,U_t)\|_2^2+\|(\nabla^3H_y,\nabla^2H_{ty})\|^2\right)\,dt\\[4mm]
			\displaystyle \leq C\left(\|(H_0,U_0)\|_3^2+\|\nabla^2\partial_y^2H_0\|^2\right)+C\delta^{1/3}.
		\end{array}
	\end{align}
\end{prop}
\hspace*{\fill}

The proof of Proposition \ref{prop:A} is postponed to Section \ref{sec:E}, 
where we establish the estimates for $H$ and $U$ separately 
and then combine them to close the time-uniform a priori estimate.

\subsection{Proof of Theorem \ref{thm:main}}
\hspace*{\fill}\\

\begin{proof}[Proof]
	We first prove the global existence of the solution 
	by the standard continuity argument. 
	Then we establish its large-time convergence to the planar rarefaction
	wave.

	By the construction of the smooth profile in Section \ref{sec:P}, we
	have
	\begin{align*}
		\displaystyle \|(h^\gamma_0-h^r_0,u^\gamma_0-u^r_0)\|
		+\|\nabla(h^\gamma_0,u^\gamma_0)\|_2\leq C\delta.
	\end{align*}
	Consequently, the initial-data condition \eqref{MS} implies
	\begin{align*}
		\displaystyle \|(H_0,U_0)\|_3
		+\|\nabla^2\partial_y^2H_0\|
		\leq C\delta_0.
	\end{align*}
	Let $\epsilon_1$ and $C$ be the constants in Proposition \ref{prop:A}. 
	We first fix $\epsilon\in(0,\epsilon_1]$ sufficiently small 
	so that the positivity of $h$ and the strict subcharacteristic 
	condition are preserved under the a prior assumption \eqref{APA}. 
	We then choose $\delta_0>0$ sufficiently small, 
	depending on this fixed $\epsilon$, 
	such that the initial perturbation satisfies
	\begin{align*}
		\displaystyle \|(H_0,U_0)\|_3
		+\|\nabla^2\partial_y^2H_0\|\leq\frac{\epsilon}{2},
	\end{align*}
	and the right-hand side of \eqref{AE} is bounded by $\epsilon^2/8$. 
	This is possible by \eqref{MS} and the smallness of the wave strength
	$\delta$.

	First, Proposition \ref{prop:L} provides a unique local solution 
	satisfying \eqref{LS}. By continuity, this solution satisfies 
	the a prior assumption \eqref{APA} on a nonempty time interval $[0,T]$. 
	Applying Proposition \ref{prop:A} on such an interval, we obtain
	\begin{align*}
		\displaystyle \sup_{0\leq t\leq T}
		\left(\|(H,U)\|_3^2+\|\nabla^2H_{yy}\|^2\right)
		\leq\frac{\epsilon^2}{8}.
	\end{align*}
	In particular, after decreasing the constant $\delta_0$ if necessary,
	\begin{align*}
		\displaystyle \sup_{0\leq t\leq T}
		\left(\|(H,U)\|_3+\|\nabla^2H_{yy}\|\right)
		\leq\frac{\epsilon}{2}.
	\end{align*}
	Thus the a priori bound \eqref{APA} is strictly improved. 
	Since the right-hand side in \eqref{AE} are independent of $T$, 
	the continuity argument and the continuation criterion 
	in Remark \ref{rem:cont} extend the solution globally in time. 
	The uniform estimate \eqref{AE} and the regularity properties 
	in \eqref{LS} yield the regularity asserted in \eqref{MR}.

	It remains to prove the time-asymptotic stability. The estimate
	\eqref{AE} gives
	\begin{align*}
		\displaystyle \int_0^\infty
		\left(\|\nabla(H,U)\|^2
		+\|\nabla(H_t,U_t)\|^2\right)\,dt<+\infty.
	\end{align*}
	Differentiating the squared gradient norm with respect to $t$
	and applying the Cauchy-Schwarz inequality yields
	\begin{align*}
		\begin{array}{l}
			\displaystyle \int_0^\infty \left|\frac{d}{dt}\|\nabla(H,U)\|^2\right|\,dt\\[3mm]
			\displaystyle \leq 2\int_0^\infty\|\nabla(H,U)\|\,\|\nabla(H_t,U_t)\|\,dt\\[3mm]
			\displaystyle \leq \int_0^\infty \left(\|\nabla(H,U)\|^2+\|\nabla(H_t,U_t)\|^2\right)\,dt<+\infty.
		\end{array}
	\end{align*}
	Thus, we have 
	\begin{align*}
		\displaystyle \lim_{t\to\infty}\|\nabla(H,U)\|=0.
	\end{align*}
	The uniform bound in \eqref{AE} together with the 
	cylinder Sobolev inequality \eqref{SL2} yields
	\begin{align*}
		\begin{array}{l}
			\displaystyle \|(H,U)\|_{L^\infty} 
			\leq C\left( \|(H,U)\|^{1/2}\|(H_x,U_x)\|^{1/2} \right.\\[3mm]
			\displaystyle\qquad\qquad\qquad\qquad\qquad \left.+\|(H_y,U_y)\|^{1/2}
			\|(H_{xy},U_{xy})\|^{1/2}\right)\rightarrow0,
		\end{array}
	\end{align*}
	as $t\to\infty$.

	Finally, the smooth profile $(h^\gamma,u^\gamma)$ converges uniformly 
	to the centered rarefaction wave $(h^r,u^r)$ by Lemma \ref{lem:SP}. 
	Reversing the constant coordinate shift does not change the 
	supremum over $\Omega$. We therefore conclude that
	\begin{align*}
		\displaystyle \lim_{t\to\infty}\sup_{(x,y)\in\Omega}
		\left|(h,u)(t,x,y)-(h^r,u^r)\left(\frac{x}{t}\right)\right|=0.
	\end{align*}
	This completes the proof of Theorem \ref{thm:main}.
\end{proof}
\hspace*{\fill}

\section{A priori energy estimates}\label{sec:E}
\hspace*{\fill}

\subsubsection*{The choice of multipliers}

Throughout this section, we assume the a priori bound \eqref{APA} with
$\epsilon+\delta^{1/2}$ sufficiently small. At each derivative level,
we combine the identities obtained with a spatial derivative of $H$ and
its time derivative as multipliers. The negative time-derivative term in
the first identity is then controlled by the relaxation dissipation in
the second. At the highest order, we also use estimates obtained by one
additional differentiation in $y$. These estimates provide the endpoint
control of $\nabla^2H_{yy}$ and the space-time dissipation of
$\nabla^3H_y$. The mixed time-boundary terms do not require additional
time regularity, since, for example,
\begin{align*}
    \displaystyle \iint_\Omega H_{txxy}H_{xxy}\,dx\,dy
    =-\iint_\Omega H_{txx}H_{xxyy}\,dx\,dy.
\end{align*}
The resulting transverse estimates are also used to close the velocity
bounds and to control $H_{xy}$ and $H_{yy}$ in $L^\infty(\Omega)$.
Below, we denote $\partial_t f_0$ by $(\partial_t f)(t=0)$.
\\

\subsection{The lower-order estimate for \texorpdfstring{$H$}{H}}
\hspace*{\fill}\\

\begin{lem}[The lower-order estimate for $H$]\label{lem:H0}
	There exists a positive constant $C$ such that for $0\leq t\leq T$,
	\begin{align} \label{LH0}
		\begin{array}{l}
			\displaystyle \|(H,H_t,\nabla H)\|^2+\int_0^t\left(\|\sqrt{h_x^{\gamma}}H\|^2+\|(H_t,\nabla H,H_{ty})\|^2\right)\,d\tau\\[3mm]
			\displaystyle \leq C\|(H_0,\partial_t H_0,\nabla H_0)\|^2+C\delta^{1/3}\\[2mm]
			\displaystyle \quad+C(\epsilon+\delta^{1/2})\int_0^t\left(\|\nabla^2H\|^2+\|H_{tx}\|^2+\|\sqrt{h_x^{\gamma}}U\|^2+\|(U_t,\nabla U,\nabla U_y)\|^2\right)\,d\tau.
		\end{array}
	\end{align}
\end{lem}

\begin{proof}
	We first use $H$ and $H_t$ as multipliers in \eqref{HC}. 

	\medskip
	\noindent $\bullet$ \textit{The multiplier $H$.}
	Multiplying \eqref{HC} by $H$ and using the product rule, we have
	\begin{align}
		\displaystyle &(HH_t)_t-H_t^2+\left(\frac{c_f}{2h}H^2\right)_t+\frac{c_fh_t}{2h^2}H^2+\frac{2g\sin\alpha}{h}h_x^{\gamma}H^2+\left[\left(g\sin\alpha-\frac{c_f\lambda_0}{2h}\right)H^2\right]_x-\frac{c_f\lambda_0h_x}{2h^2}H^2 \notag \\[1mm]
		\displaystyle &\quad+[2(u^{\gamma}-\lambda_0)H_tH]_x-2(u^{\gamma}-\lambda_0)H_tH_x-2u_x^{\gamma}H_tH-\left[\big(g\cos\alpha\,h^{\gamma}-(u^{\gamma}-\lambda_0)^2\big)H_xH\right]_x \notag \\[1mm]
		\displaystyle &\quad+\big(g\cos\alpha\,h^{\gamma}-(u^{\gamma}-\lambda_0)^2\big)H_x^2-\frac{g\cos\alpha}{3}\left(\frac{H}{h}(h^3)_y\right)_y+g\cos\alpha\,h^{\gamma}H_y^2 \notag \\[1mm]
		\displaystyle &\quad-\frac{g\cos\alpha}{3c_f}\left(H(h^3)_{yt}\right)_y+\left(\frac{g\cos\alpha}{2c_f}h^2H_y^2\right)_t+\frac{g\cos\alpha}{c_f}hh_tH_y^2 \label{HyI} \\
		\displaystyle &\quad-\frac{g\cos\alpha}{3c_f}\left[H(h^3)_{yy}(u-\lambda_0)\right]_x+\frac{g\cos\alpha}{3c_f}(h^3)_{yy}(u-\lambda_0)H_x \notag \\[1mm]
		\displaystyle &=(BH)_x-BH_x-2\lambda_0u_x^{\gamma}H_xH-(u_t^{\gamma}-\lambda_0u_x^{\gamma})H_xH-2u_x^{\gamma}(H_t-\lambda_0H_x)H-\left[(u_t^{\gamma}-\lambda_0u_x^{\gamma})H^2\right]_x \notag \\[3mm]
		\displaystyle &\quad+2(u_t^{\gamma}-\lambda_0u_x^{\gamma})HH_x+\left[h_x(U_t-\lambda_0U_x)+h_xu_x^{\gamma}U+h_xuU_x+g\cos\alpha\,h_xH_x\right]H \notag \\[3mm]
		\displaystyle &\quad-\frac{g\cos\alpha}{2c_f}\left[h(h^2)_yU_yH\right]_x+\frac{g\cos\alpha}{2c_f}(h^2)_yU_y(h^{\gamma}H_x-h_x^{\gamma}H)-[(hF)_x+h_xF]H, \notag
	\end{align}
	where $B$ denotes the expression in the first $x$-divergence on the
	right-hand side of \eqref{HC}, namely,
	\begin{align*}
		\displaystyle B={}&-H_xu^{\gamma}U-Hu_x^{\gamma}u-h_xuU+hu_x^{\gamma}U+g\cos\alpha\,HH_x\\[1mm]
		\displaystyle &-2(H_t-\lambda_0H_x)U+\frac{2g\sin\alpha}{c_f}h^{\gamma}h_x^{\gamma}U.
	\end{align*}
	In deriving \eqref{HyI}, we used $h_y=H_y$, $(H/h)_y=h^{\gamma}H_y/h^2$,
	$(h^3)_y=3h^2H_y$ and $hH_x-h_xH=h^{\gamma}H_x-h_x^{\gamma}H$.
	Upon integration over $\Omega$, the total spatial derivatives vanish by
	periodicity in $y$
	and integration by parts in $x$.

	To extract the weighted dissipation, we use $h=h^{\gamma}+H$ and the
	profile equation \eqref{PS2} to obtain
	\begin{align} \label{HRHSE}
		\displaystyle \frac{c_f}{2h^2}(h_t^{\gamma}-\lambda_0h_x^{\gamma})H^2+\frac{2g\sin\alpha}{h}h_x^{\gamma}H^2=\frac{g\sin\alpha}{h}h_x^{\gamma}H^2+\frac{g\sin\alpha}{h^2}h_x^{\gamma}H^3.
	\end{align}
	By \eqref{hgD}, \eqref{PS2} and the a priori bounds
	\eqref{APA}-\eqref{HU-inf},
	\begin{align} \label{HRHSB}
		\begin{array}{l}
			\displaystyle |u^{\gamma}-\lambda_0|\leq C\delta,\qquad |h_t^{\gamma}|+|u_x^{\gamma}|+|u_t^{\gamma}-\lambda_0u_x^{\gamma}|\leq Ch_x^{\gamma}\leq C\delta,\\[3mm]
			\displaystyle |H|+|U|+|\nabla H|+|\nabla U|\leq C\epsilon,\qquad h\geq h_-/2.
		\end{array}
	\end{align}
	In particular, for $Z=H$ or $U$ and $W=H_t,H_x,U_t$ or $U_x$, the
	weighted Young inequality gives
	\begin{align} \label{WPY}
		\displaystyle \iint_\Omega h_x^{\gamma}|Z||W|\,dx\,dy
		\leq C\delta^{1/2}\left(\|\sqrt{h_x^{\gamma}}Z\|^2+\|W\|^2\right).
	\end{align}
	We split $h_x=H_x+h_x^{\gamma}$ and $h_t=H_t+h_t^{\gamma}$ in
	\eqref{HyI}.
	Then the error in \eqref{HRHSE}, the mixed longitudinal term, the
	correction
	$(u^{\gamma}-\lambda_0)^2H_x^2$, the profile part of $hh_tH_y^2$,
	and the products involving $B$ and the longitudinal derivatives on the
	right-hand side
	are bounded, after integration over $\Omega$, by
	$C(\epsilon+\delta^{1/2})\| (\sqrt{h_x^{\gamma}}(H,U),H_t,\nabla H,U_t,U_x)\|^2$,
	due to \eqref{HRHSB}-\eqref{WPY}.
	Consequently, \eqref{HyI} yields
	\begin{align} \label{HHB}
		\begin{array}{l}
			\displaystyle \frac{d}{dt}\iint_\Omega\left(HH_t+\frac{c_f}{2h}H^2+\frac{g\cos\alpha}{2c_f}h^2H_y^2\right)\,dx\,dy\\[4mm]
			\displaystyle \quad +\iint_\Omega\left[\frac{g\sin\alpha}{h^{\gamma}}h_x^{\gamma} H^2+g\cos\alpha\,h^{\gamma}(H_x^2+H_y^2)-H_t^2\right]\,dx\,dy\\[4mm]
			\displaystyle \leq-\iint_\Omega\frac{c_f}{2h^2}(H_t-\lambda_0H_x)H^2\,dx\,dy-\frac{g\cos\alpha}{c_f}\iint_\Omega hH_y^2H_t\,dx\,dy\\[4mm]
			\displaystyle \quad-\frac{g\cos\alpha}{3c_f}\iint_\Omega(h^3)_{yy}(u-\lambda_0)H_x\,dx\,dy+\frac{g\cos\alpha}{2c_f}\iint_\Omega(h^2)_yU_y(h^{\gamma} H_x-h_x^{\gamma} H)\,dx\,dy\\[3mm]
			\displaystyle \quad-\iint_\Omega[(hF)_x+h_xF]H\,dx\,dy\\[3mm]
			\displaystyle \quad+C(\epsilon+\delta^{1/2})\iint_\Omega \Big(h_x^{\gamma}(H^2+U^2)+H_t^2+|\nabla H|^2+U_t^2+U_x^2\Big)\,dx\,dy.
		\end{array}
	\end{align}
	
	Next, we focus on the error terms in \eqref{HHB}. The first integral
	yields a cubic term in the energy functional:
	\begin{align} 
		\displaystyle &-\iint_\Omega\frac{c_f}{2h^2}(H_t-\lambda_0H_x)H^2\,dx\,dy\notag\\[2mm]
		\displaystyle &=-\frac{d}{dt}\iint_\Omega\frac{c_f}{6h^2}H^3\,dx\,dy-\iint_\Omega\frac{c_f}{3h^3}(h_t^{\gamma}-\lambda_0h_x^{\gamma})H^3\,dx\,dy-\iint_\Omega\frac{c_f}{3h^3}(H_t-\lambda_0H_x)H^3\,dx\,dy\notag\\[2mm]
		\displaystyle &\leq-\frac{d}{dt}\iint_\Omega\frac{c_f}{6h^2}H^3\,dx\,dy+C\|H\|_{L^\infty}\|\sqrt{h_x^{\gamma}}H\|^2+C(\|H_t\|+\|H_x\|)\|H\|\|H\|_{L^\infty}^2 \label{CCT}\\[2mm]
		\displaystyle &\leq-\frac{d}{dt}\iint_\Omega\frac{c_f}{6h^2}H^3\,dx\,dy+C\epsilon\|\sqrt{h_x^{\gamma}}H\|^2+C(\|H_t\|+\|H_x\|)\|H\|\big(\|H\|\|H_x\|+\|H_y\|\|H_{xy}\|\big)\notag\\[2mm]
		\displaystyle &\leq-\frac{d}{dt}\iint_\Omega\frac{c_f}{6h^2}H^3\,dx\,dy+C\epsilon\big(\|\sqrt{h_x^{\gamma}}H\|^2+\|H_t\|^2+\|H_x\|^2+\|H_{xy}\|^2\big), \notag
	\end{align}
	where we use the cylinder Sobolev inequality \eqref{SL2}, the H\"older
	inequality, the Young inequality, and the a priori assumption
	\eqref{APA}.
	The second and fourth integrals are estimated directly as follows: 
	\begin{align*}
		\displaystyle &\left|\frac{g\cos\alpha}{c_f}\iint_\Omega hH_y^2H_t\,dx\,dy\right|+\left|\frac{g\cos\alpha}{2c_f}\iint_\Omega(h^2)_yU_y(h^{\gamma}H_x-h_x^{\gamma}H)\,dx\,dy\right|\\[2mm]
		\displaystyle &\leq C\epsilon\big(\|H_t\|^2+\|\nabla H\|^2+\|U_y\|^2\big),
	\end{align*}
	where we use the Young inequality and \eqref{HRHSB}. 
	For the transverse transport term, the shift in \eqref{CS} is essential.
	Using $(h^3)_{yy}=6hH_y^2+3h^2H_{yy}$,
	$\|u-\lambda_0\|_{L^\infty}\leq C(\epsilon+\delta)$ and the Sobolev
	inequality for the $L^4$ norm \eqref{SL}, we have
	\begin{align*}
		\displaystyle &\left|\frac{g\cos\alpha}{3c_f}\iint_\Omega(h^3)_{yy}(u-\lambda_0)H_x\,dx\,dy\right| \\[2mm]
		\displaystyle &\leq C(\epsilon+\delta)(\|H_y\|_{L^4}^2+\|H_{yy}\|)\|H_x\|\leq C(\epsilon+\delta)(\|H_x\|^2+\|H_y\|_1^2).
	\end{align*}
	Finally, since the integral of $(FH^2)_x$ vanishes, using
	$|F|\leq Ch_x^{\gamma}$,
	$|F_x|\leq C((h_x^{\gamma})^2+|h_{xx}^{\gamma}|)$, the a priori
	assumption \eqref{APA} and the Sobolev inequality \eqref{SL2}, we have  
	\begin{align*}
		\displaystyle &\left|\iint_\Omega[(hF)_x+h_xF]H\,dx\,dy\right|=\left|\iint_\Omega(2h_x^{\gamma}F+h^{\gamma}F_x)H\,dx\,dy\right| \\[2mm]
		\displaystyle &\leq C\iint_\Omega[(h_x^{\gamma})^2+|h_{xx}^{\gamma}|]|H|\,dx\,dy \\[2mm]
		\displaystyle &\leq\frac12\iint_\Omega\frac{g\sin\alpha}{h^{\gamma}}h_x^{\gamma} H^2\,dx\,dy+C\|h_x^{\gamma}\|_{L^3(\mathbb R)}^3+C\|h_{xx}^{\gamma}\|_{L^1(\mathbb R)}\|H\|_{L^\infty} \\[2mm]
		\displaystyle &\leq\frac12\iint_\Omega\frac{g\sin\alpha}{h^{\gamma}}h_x^{\gamma} H^2\,dx\,dy+C\epsilon(\|H_x\|^2+\|H_{xy}\|^2)+C\big(\|h_x^{\gamma}\|_{L^3(\mathbb R)}^3+\epsilon^{1/3}\|h_{xx}^{\gamma}\|_{L^1(\mathbb R)}^{4/3}\big).
	\end{align*}
	By \eqref{hgI}, the last two terms contribute at most $C\delta^{1/3}$
	after integration in time.
	The cubic term in \eqref{CCT} is a small perturbation of the quadratic
	energy. Indeed, since $|H|\leq C\epsilon$ and
	$|h^{\gamma}-h_+|\leq\delta$,
	\begin{align*}
		\displaystyle \frac{c_f}{2h}H^2+\frac{c_f}{6h^2}H^3+\frac{g\cos\alpha}{2c_f}h^2H_y^2\geq\frac{c_f}{2h_+}(1-C(\epsilon+\delta))H^2+\frac{g\cos\alpha}{2c_f}h_+^2(1-C(\epsilon+\delta))H_y^2.
	\end{align*}
	Integrating \eqref{HHB} in time and using the preceding estimates yields
	\begin{align} \label{H1I}
		\begin{array}{l}
			\displaystyle \iint_\Omega\left[\frac{c_f}{2h_+}(1-C(\epsilon+\delta))H^2+HH_t+\frac{g\cos\alpha}{2c_f}h_+^2(1-C(\epsilon+\delta))H_y^2\right]\,dx\,dy\\[3mm]
			\displaystyle \quad+\int_0^t\iint_\Omega\left[\frac{g\sin\alpha}{2h_+}h_x^{\gamma} H^2+g\cos\alpha\,h_+(H_x^2+H_y^2)-H_t^2\right]\,dx\,dy\,d\tau\\[5mm]
			\displaystyle \leq C\|(H_0,\partial_y H_0, \partial_t H_0)\|^2+C\delta^{1/3}\\[2mm]
			\displaystyle \quad+C(\epsilon+\delta^{1/2})\int_0^t\|(\sqrt{h_x^{\gamma}}H,H_t,\nabla H,\nabla^2H,\sqrt{h_x^{\gamma}}U,U_t,\nabla U)\|^2\,d\tau.
		\end{array}
	\end{align}

		\medskip
	\noindent $\bullet$ \textit{The multiplier $H_t$.}
	Multiplying \eqref{HC} by $H_t$ and using $(h^3)_y=3h^2H_y$, we obtain
	\begin{align} 
		\displaystyle &\left(\frac{H_t^2}{2}\right)_t+\frac{c_f}{h}H_t^2+\frac{2g\sin\alpha}{h}h_x^\gamma HH_t+\left(2g\sin\alpha-\frac{c_f\lambda_0}{h}\right)H_xH_t+[(u^\gamma-\lambda_0)H_t^2]_x-u_x^\gamma H_t^2 \notag\\[1mm]
		\displaystyle &\quad-\left[\big(g\cos\alpha\,h^\gamma-(u^\gamma-\lambda_0)^2\big)H_xH_t\right]_x+\left[\big(g\cos\alpha\,h^\gamma-(u^\gamma-\lambda_0)^2\big)\frac{H_x^2}{2}\right]_t \notag\\[1mm]
		\displaystyle &\quad-\big(g\cos\alpha\,h^\gamma-(u^\gamma-\lambda_0)^2\big)_t\frac{H_x^2}{2}-g\cos\alpha\,(hH_yH_t)_y+\left(\frac{g\cos\alpha}{2}hH_y^2\right)_t \notag\\[1mm]
		\displaystyle &\quad-g\cos\alpha\left(\frac{h_t}{2}+H_t\right)H_y^2-\frac{g\cos\alpha}{c_f}[(h^2H_y)_tH_t]_y+\frac{g\cos\alpha}{c_f}\left(h^2H_{ty}^2+2hh_tH_yH_{ty}\right) \notag\\[1mm]
		\displaystyle &\quad-\frac{g\cos\alpha}{3c_f}[(h^3)_{yy}(u-\lambda_0)H_t]_x+\frac{g\cos\alpha}{3c_f}(h^3)_{yy}(u-\lambda_0)H_{tx} \label{HtI}\\[1mm]
		\displaystyle &=(BH_t)_x-BH_{tx}-\left[2u_x^\gamma H_t+(u_t^\gamma-\lambda_0u_x^\gamma)H_x+(u_{xt}^\gamma-\lambda_0u_{xx}^\gamma)H\right]H_t \notag\\[2mm]
		\displaystyle &\quad+h_x\left[U_t+(u-\lambda_0)U_x+u_x^\gamma U+g\cos\alpha\,H_x\right]H_t-\frac{g\cos\alpha}{c_f}(h^2H_yU_yH_t)_x \notag\\[1mm]
		\displaystyle &\quad+\frac{g\cos\alpha}{c_f}hH_yU_y(hH_{tx}-h_xH_t)-[(hF)_x+h_xF]H_t. \notag
	\end{align}
	By \eqref{PS2}, \eqref{APA}-\eqref{TD} and \eqref{HRHSB},
	\begin{align*}
		\displaystyle \|h-h_+\|_{L^\infty}+\|h_t\|_{L^\infty}+\|u-\lambda_0\|_{L^\infty}
		+\left\|g\sin\alpha-\frac{c_f\lambda_0}{h}\right\|_{L^\infty}\leq C(\epsilon+\delta).
	\end{align*}
	Integrating \eqref{HtI} over $\Omega$, and using \eqref{WPY} for the
	profile terms and
	$\|H_y\|_{L^\infty}\leq C\epsilon$ for the products involving $U_y$ gives
	\begin{align} \label{HtB}
		\begin{array}{l}
			\displaystyle \frac{d}{dt}\iint_\Omega\left[\frac{H_t^2}{2}+\big(g\cos\alpha\,h^\gamma-(u^\gamma-\lambda_0)^2\big)\frac{H_x^2}{2}+\frac{g\cos\alpha}{2}hH_y^2\right]\,dx\,dy\\[3mm]
			\displaystyle \quad+\iint_\Omega\left(\frac{c_f}{h_+}H_t^2+g\sin\alpha\,H_xH_t+\frac{g\cos\alpha}{c_f}h_+^2H_{ty}^2\right)\,dx\,dy\\[3mm]
			\displaystyle \leq-\frac{g\cos\alpha}{3c_f}\iint_\Omega(h^3)_{yy}(u-\lambda_0)H_{tx}\,dx\,dy-\iint_\Omega[(hF)_x+h_xF]H_t\,dx\,dy\\[4mm]
			\displaystyle \quad+C(\epsilon+\delta^{1/2})\|(\sqrt{h_x^\gamma}(H,U),H_t,\nabla H,\nabla H_t,U_t,\nabla U)\|^2.
		\end{array}
	\end{align}
	
	As in the estimate with multiplier $H$, the shift \eqref{CS} gives
	\begin{align*}
		\displaystyle \left|\frac{g\cos\alpha}{3c_f}\iint_\Omega(h^3)_{yy}(u-\lambda_0)H_{tx}\,dx\,dy\right|
		\leq C(\epsilon+\delta)(\|H_y\|_1^2+\|H_{tx}\|^2).
	\end{align*}
	Splitting $h=h^\gamma+H$ and applying \eqref{WPY} and the Young
	inequality gives
	\begin{align*}
		\displaystyle &\left|\iint_\Omega[(hF)_x+h_xF]H_t\,dx\,dy\right|\\[3mm]
		\displaystyle &\leq C\delta^{1/2}(\|\sqrt{h_x^\gamma}H\|^2+\|H_x\|^2+\|H_t\|^2)
		+C\delta^{-1/2}\left(\|h_x^\gamma\|_{L^4(\mathbb R)}^4+\|h_{xx}^\gamma\|_{L^2(\mathbb R)}^2\right).
	\end{align*}
	By \eqref{hgI}, the last two terms contribute at most $C\delta^{1/2}$
	after integration over time.
	Integrating \eqref{HtB} and using $|h-h_+|\leq C(\epsilon+\delta)$, we
	conclude that
	\begin{align} \label{H2I}
		\begin{array}{l}
			\displaystyle \iint_\Omega\left[\frac{H_t^2}{2}+\frac{g\cos\alpha\,h_+}{2}(1-C\delta)H_x^2+\frac{g\cos\alpha\,h_+}{2}(1-C(\epsilon+\delta))H_y^2\right]\,dx\,dy\\[3mm]
			\displaystyle \quad+\int_0^t\iint_\Omega\left[\frac{c_f}{h_+}H_t^2+\frac{g\cos\alpha}{c_f}h_+^2H_{ty}^2+g\sin\alpha\,H_xH_t\right]\,dx\,dy\,d\tau\\[4mm]
			\displaystyle \leq C\|(\partial_t H_0, \nabla H_0)\|^2+C\delta^{1/2}\\[2mm]
			\displaystyle \quad+C(\epsilon+\delta^{1/2})\int_0^t\|(\sqrt{h_x^{\gamma}}H,\nabla H,H_t,\nabla H_t,\nabla^2H)\|^2\,d\tau\\[3mm]
			\displaystyle \quad+C(\epsilon+\delta^{1/2})\int_0^t\|(\sqrt{h_x^{\gamma}}U,U_t,\nabla U,\nabla U_y)\|^2\,d\tau.
		\end{array}
	\end{align}

	\medskip
	\noindent $\bullet$ \textit{Combination of the two estimates.}
	By \eqref{SC}, $g\sin^2\alpha\,h_+<c_f^2\cos\alpha$. For
	$k=2c_f\cos\alpha/(g\sin^2\alpha)$, we have
	\begin{align*}
		\displaystyle k>\frac{h_+}{c_f},\qquad
		g^2\sin^2\alpha\,k^2-4g\cos\alpha\,c_fk+4g\cos\alpha\,h_+<0.
	\end{align*}
	Thus both quadratic forms are positive definite, and for some $C>0$,
	\begin{align} \label{QC}
		\begin{array}{l}
			\displaystyle \frac{c_f}{2h_+}H^2+HH_t+\frac{k}{2}H_t^2\geq C(H^2+H_t^2),\\[2mm]
			\displaystyle g\cos\alpha\,h_+H_x^2+\left(\frac{kc_f}{h_+}-1\right)H_t^2+kg\sin\alpha\,H_xH_t\geq C(H_x^2+H_t^2).
		\end{array}
	\end{align}
	Adding \eqref{H1I} and $k$ times \eqref{H2I} together, we obtain the
	lower-order estimate
	\begin{align} \label{H0C}
		\begin{array}{l}
			\displaystyle \|(H,H_t,\nabla H)\|^2+\int_0^t\left(\|\sqrt{h_x^{\gamma}}H\|^2+\|(H_t,\nabla H,H_{ty})\|^2\right)\,d\tau\\[3mm]
			\displaystyle \leq C\|(H_0, \partial_t H_0,\nabla H_0)\|^2+C\delta^{1/3}\\[1mm]
			\displaystyle \quad+C(\epsilon+\delta^{1/2})\int_0^t\left(\|\nabla^2H\|^2+\|H_{tx}\|^2+\|\sqrt{h_x^{\gamma}}U\|^2+\|(U_t,\nabla U,\nabla U_y)\|^2\right)\,d\tau.
		\end{array}
	\end{align}
	The remaining terms are controlled by the subsequent higher-order and
	velocity estimates.
\end{proof}
\hspace*{\fill}

\subsection{The first-order estimate for \texorpdfstring{$H$}{H}}\label{sec:H1}
\hspace*{\fill}\\

\begin{lem}[The first spatial derivatives of $H$]\label{lem:H1}
	There exists a positive constant $C$ such that for $0\leq t\leq T$,
	\begin{align} \label{LH1}
		\begin{array}{l}
			\displaystyle \|(\nabla H,\nabla H_t,\nabla^2H)\|^2+\int_0^t\|(\nabla H_t,\nabla^2H,\nabla H_{ty})\|^2\,d\tau\\[4mm]
			\displaystyle \le C\|(\nabla H_0,\nabla \partial_t H_0,\nabla^2 H_0)\|^2+C\delta^{1/2}\\[2mm]
			\displaystyle \quad+C(\epsilon+\delta^{1/2})\int_0^t\|(\sqrt{h_x^{\gamma}}H,H_t,\nabla H,H_{txx},\nabla^3H)\|^2\,d\tau\\[3mm]
			\displaystyle \quad+C(\epsilon+\delta^{1/2})\int_0^t\|(\sqrt{h_x^{\gamma}}U,U_t,\nabla U,\nabla U_t,\nabla^2U)\|^2\,d\tau.
		\end{array}
	\end{align}
\end{lem}

\begin{proof}
	Let $\mathcal{D}\in\{\partial_x,\partial_y\}$ for $j=1$. We derive the
	identities for both directions simultaneously; the same identities will
	also be used for
	$\mathcal{D}\in\{\partial_{xx},\partial_{xy},\partial_{yy}\}$ with $j=2$
	in Lemma \ref{lem:H2}.
	To avoid losing a longitudinal derivative, we combine $B$ in the first
	flux on the right-hand side of \eqref{HC} with the longitudinal flux on
	the left-hand side:
	\begin{align} \label{BF}
		\begin{array}{l}
			\displaystyle \big[g\cos\alpha\,h^\gamma-(u^\gamma-\lambda_0)^2\big]H_x+B\\[2mm]
			\displaystyle =\big[g\cos\alpha\,h-(u-\lambda_0)^2\big]H_x-2UH_t-Hu_x^\gamma u-h_x^\gamma uU+hu_x^\gamma U+\frac{2g\sin\alpha}{c_f}h^\gamma h_x^\gamma U.
		\end{array}
	\end{align}
	Applying $\mathcal{D}$ to \eqref{HC} and using \eqref{BF} and
	$(h^3)_y=3h^2H_y$, we obtain
	\begin{align} \label{DC}
		\begin{array}{l}
			\displaystyle \mathcal{D}H_{tt}+\frac{c_f}{h}\mathcal{D}H_t+\left(2g\sin\alpha-\frac{c_f\lambda_0}{h}\right)\mathcal{D}H_x+2(u-\lambda_0)\mathcal{D}H_{tx}\\[3mm]
			\displaystyle \quad-\big[g\cos\alpha\,h-(u-\lambda_0)^2\big]\mathcal{D}H_{xx}-g\cos\alpha\,h\mathcal{D}H_{yy}-\frac{g\cos\alpha}{c_f}\partial_y\partial_t \mathcal{D}(h^2H_y)\\[3mm]
			\displaystyle =\frac{g\cos\alpha}{c_f}h^2\big[(u-\lambda_0)\mathcal{D}H_{xyy}-H_y\mathcal{D}U_{xy}\big]-\mathcal{D}(2h_x^\gamma F+h^\gamma F_x)+R_{\mathcal{D}},
		\end{array}
	\end{align}
	where $R_{\mathcal{D}}$ consists of the remaining terms in the
	differentiated equation, and
	$[\mathcal{D},f]G=\mathcal{D}(fG)-f\mathcal{D}G$. In writing \eqref{DC}
	we used the shift \eqref{CS} to retain the small factor $u-\lambda_0$ in
	the highest-order transverse transport term. For convenience, the norms
	repeatedly appearing in the remainder estimates are denoted by
	\begin{align*}
		\begin{array}{l}
			\displaystyle N_1^2=\|\sqrt{h_x^\gamma}(H,U)\|^2+\|(H_t,\nabla H)\|_2^2+\|(U_t,\nabla U)\|_1^2,\\[2mm]
			\displaystyle N_2^2=\|\sqrt{h_x^\gamma}(H,U)\|^2+\|(H_t,U_t,\nabla H,\nabla U)\|_2^2+
			\|\nabla^2H_{ty}\|^2+\|\nabla^3H_y\|^2.
		\end{array}
	\end{align*}

	\medskip
	\noindent $\bullet$ \textit{The multiplier $\mathcal{D}H$.}
	Multiplying \eqref{DC} by $\mathcal{D}H$ and using the product rule, we
	have
	\begin{align} \label{DZI}
		\begin{array}{l}
			\displaystyle (\mathcal{D}H\,\mathcal{D}H_t)_t-|\mathcal{D}H_t|^2+\left(\frac{c_f}{2h}|\mathcal{D}H|^2\right)_t+\frac{c_fh_t}{2h^2}|\mathcal{D}H|^2\\[3mm]
			\displaystyle \quad+\left[\left(g\sin\alpha-\frac{c_f\lambda_0}{2h}\right)|\mathcal{D}H|^2\right]_x-\frac{c_f\lambda_0h_x}{2h^2}|\mathcal{D}H|^2\\[4mm]
			\displaystyle \quad+[2(u-\lambda_0)\mathcal{D}H_t\mathcal{D}H]_x-2(u-\lambda_0)\mathcal{D}H_t\mathcal{D}H_x-2u_x\mathcal{D}H_t\mathcal{D}H\\[3mm]
			\displaystyle \quad-\left[\big(g\cos\alpha\,h-(u-\lambda_0)^2\big)\mathcal{D}H_x\mathcal{D}H\right]_x+\big(g\cos\alpha\,h-(u-\lambda_0)^2\big)|\mathcal{D}H_x|^2\\[3mm]
			\displaystyle \quad+\big(g\cos\alpha\,h-(u-\lambda_0)^2\big)_x\mathcal{D}H_x\mathcal{D}H-g\cos\alpha(h\mathcal{D}H_y\mathcal{D}H)_y+g\cos\alpha\,h|\mathcal{D}H_y|^2\\[2mm]
			\displaystyle \quad+g\cos\alpha\,h_y\mathcal{D}H_y\mathcal{D}H-\frac{g\cos\alpha}{c_f}\big[\partial_t \mathcal{D}(h^2H_y)\mathcal{D}H\big]_y+\left(\frac{g\cos\alpha}{2c_f}h^2|\mathcal{D}H_y|^2\right)_t\\[3mm]
			\displaystyle \quad+\frac{g\cos\alpha}{c_f}\left(hh_t|\mathcal{D}H_y|^2+\partial_t([\mathcal{D},h^2]H_y)\mathcal{D}H_y\right)\\[3mm]
			\displaystyle =\frac{g\cos\alpha}{c_f}h^2\big[(u-\lambda_0)\mathcal{D}H_{xyy}-H_y\mathcal{D}U_{xy}\big]\mathcal{D}H-\mathcal{D}(2h_x^\gamma F+h^\gamma F_x)\mathcal{D}H+R_{\mathcal{D}}\mathcal{D}H.
		\end{array}
	\end{align}
	Here the mixed time and transverse derivative was decomposed using
	$\mathcal{D}(h^2H_y)=h^2\mathcal{D}H_y+[\mathcal{D},h^2]H_y$.
	By \eqref{hgD}, \eqref{APA}-\eqref{TD} and \eqref{SL}-\eqref{SL2}, for
	$\mathcal{D}$ of order $j=1,2$,
	\begin{align} \label{DB}
		\displaystyle \|R_{\mathcal{D}}\|+\|\partial_t([\mathcal{D},h^2]H_y)\|\leq C(\epsilon+\delta^{1/2})N_j.
	\end{align}
	The principal terms have been isolated in \eqref{DC} via \eqref{BF}.
	The remaining products are estimated by \eqref{hgD}, \eqref{WPY},
	\eqref{HU-inf} and the Sobolev inequalities. In particular, for 
	$\mathcal{D}=\partial_{xx}$, it follows from \eqref{SL} and \eqref{APA} that
	\begin{align*}
		\displaystyle \|H_{xyy}U_{xx}\|
		\leq C\|H_{xyy}\|^{1/2}\|H_{xyy}\|_1^{1/2}
		\|U_{xx}\|^{1/2}\|U_{xx}\|_1^{1/2}
		\leq C\epsilon N_2.
	\end{align*}
	Integrating \eqref{DZI} over $\Omega$, the spatial fluxes vanish. By
	\eqref{HRHSB}, \eqref{HU-inf}, \eqref{TD} and \eqref{DB}, we replace the
	gradient coefficients by $g\cos\alpha\,h_+$ and bound the coefficient
	errors and commutators by $C(\epsilon+\delta^{1/2})N_j^2$. Thus we
	obtain
	\begin{align} \label{DZ}
		\begin{array}{l}
			\displaystyle \frac{d}{dt}\iint_\Omega\left(\mathcal{D}H\,\mathcal{D}H_t+\frac{c_f}{2h}|\mathcal{D}H|^2+\frac{g\cos\alpha}{2c_f}h^2|\mathcal{D}H_y|^2\right)\,dx\,dy\\[3mm]
			\displaystyle \quad+\iint_\Omega\left(g\cos\alpha\,h_+|\nabla \mathcal{D}H|^2-|\mathcal{D}H_t|^2\right)\,dx\,dy\\[3mm]
			\displaystyle \leq\frac{g\cos\alpha}{c_f}\iint_\Omega h^2\big[(u-\lambda_0)\mathcal{D}H_{xyy}-H_y\mathcal{D}U_{xy}\big]\mathcal{D}H\,dx\,dy\\[3mm]
			\displaystyle \quad-\iint_\Omega \mathcal{D}(2h_x^\gamma F+h^\gamma F_x)\mathcal{D}H\,dx\,dy+C(\epsilon+\delta^{1/2})N_j^2.
		\end{array}
	\end{align}
	
	For the first integral, integration by parts in $x$ gives
	\begin{align*}
		\displaystyle &\iint_\Omega h^2\big[(u-\lambda_0)\mathcal{D}H_{xyy}-H_y\mathcal{D}U_{xy}\big]\mathcal{D}H\,dx\,dy\\[1mm]
		\displaystyle &=-\iint_\Omega h^2\big[(u-\lambda_0)\mathcal{D}H_{yy}-H_y\mathcal{D}U_y\big]\mathcal{D}H_x\,dx\,dy\\[1mm]
		\displaystyle &\quad-\iint_\Omega\big[(h^2(u-\lambda_0))_x\mathcal{D}H_{yy}-(h^2H_y)_x\mathcal{D}U_y\big]\mathcal{D}H\,dx\,dy.
	\end{align*}
	Its absolute value is bounded by
	$C(\epsilon+\delta)(\|\mathcal{D}H_{yy}\|+\|\mathcal{D}U_y\|)(\|\mathcal{D}H_x\|+\|\mathcal{D}H\|)\leq C(\epsilon+\delta)N_j^2$
	by \eqref{HU-inf} and the shift \eqref{CS}.
	The last integral together with \eqref{F} and \eqref{hgD}-\eqref{hgI}
	yields
	\begin{align} \label{DR}
		\begin{array}{l}
			\displaystyle \int_0^t\|\mathcal{D}(2h_x^\gamma F+h^\gamma F_x)\|^2\,d\tau\\[2mm]
			\displaystyle \quad\leq C\int_0^t\Big(\|h_x^\gamma\|_{L^4(\mathbb R)}^4+\sum_{\ell=2}^{j+2}\|\partial_x^\ell h^\gamma\|_{L^2(\mathbb R)}^2\Big)d\tau\leq C\delta.
		\end{array}
	\end{align}
	Integrating over time $[0,t]$ for \eqref{DZ} yields 
	\begin{align} \label{DZB}
		\begin{array}{l}
			\displaystyle \left.\iint_\Omega\left(\mathcal{D}H\,\mathcal{D}H_t+\frac{c_f}{2h}|\mathcal{D}H|^2+\frac{g\cos\alpha}{2c_f}h^2|\mathcal{D}H_y|^2\right)\,dx\,dy\right|_0^t\\[3mm]
			\displaystyle \quad+\int_0^t\iint_\Omega\left(g\cos\alpha\,h_+|\nabla \mathcal{D}H|^2-|\mathcal{D}H_t|^2\right)\,dx\,dy\,d\tau\\[3mm]
			\displaystyle \leq C\delta^{1/2}+C(\epsilon+\delta^{1/2})\int_0^t N_j^2\,d\tau.
		\end{array}
	\end{align}

	\medskip
	\noindent $\bullet$ \textit{The multiplier $\mathcal{D}H_t$.}
	Multiplying \eqref{DC} by $\mathcal{D}H_t$ yields
	\begin{align} \label{DTI}
		\begin{array}{l}
			\displaystyle \left(\frac{|\mathcal{D}H_t|^2}{2}\right)_t+\frac{c_f}{h}|\mathcal{D}H_t|^2+\left(2g\sin\alpha-\frac{c_f\lambda_0}{h}\right)\mathcal{D}H_x\mathcal{D}H_t+[(u-\lambda_0)|\mathcal{D}H_t|^2]_x-u_x|\mathcal{D}H_t|^2\\[3mm]
			\displaystyle \quad-\left[\big(g\cos\alpha\,h-(u-\lambda_0)^2\big)\mathcal{D}H_x\mathcal{D}H_t\right]_x+\left[\big(g\cos\alpha\,h-(u-\lambda_0)^2\big)\frac{|\mathcal{D}H_x|^2}{2}\right]_t\\[3mm]
			\displaystyle \quad-\big(g\cos\alpha\,h-(u-\lambda_0)^2\big)_t\frac{|\mathcal{D}H_x|^2}{2}+\big(g\cos\alpha\,h-(u-\lambda_0)^2\big)_x\mathcal{D}H_x\mathcal{D}H_t\\[5mm]
			\displaystyle \quad-g\cos\alpha(h\mathcal{D}H_y\mathcal{D}H_t)_y+\left(\frac{g\cos\alpha}{2}h|\mathcal{D}H_y|^2\right)_t-\frac{g\cos\alpha}{2}h_t|\mathcal{D}H_y|^2+g\cos\alpha\,h_y\mathcal{D}H_y\mathcal{D}H_t\\[5mm]
			\displaystyle \quad-\frac{g\cos\alpha}{c_f}[\partial_t \mathcal{D}(h^2H_y)\mathcal{D}H_t]_y+\frac{g\cos\alpha}{c_f}h^2|\mathcal{D}H_{ty}|^2+\frac{g\cos\alpha}{c_f}\left[2hh_t\mathcal{D}H_y+\partial_t([\mathcal{D},h^2]H_y)\right]\mathcal{D}H_{ty}\\[5mm]
			\displaystyle =\frac{g\cos\alpha}{c_f}h^2\big[(u-\lambda_0)\mathcal{D}H_{xyy}-H_y\mathcal{D}U_{xy}\big]\mathcal{D}H_t-\mathcal{D}(2h_x^\gamma F+h^\gamma F_x)\mathcal{D}H_t+R_{\mathcal{D}}\mathcal{D}H_t.
		\end{array}
	\end{align}
	Integrating \eqref{DTI} over $\Omega$ and applying \eqref{DB} together
	with $|h-h_+|+|g\sin\alpha-c_f\lambda_0/h|\leq C(\epsilon+\delta)$ as in
	Lemma \ref{lem:H0}, we obtain
	\begin{align} \label{DT}
		\begin{array}{l}
			\displaystyle \frac{d}{dt}\iint_\Omega\left[\frac{|\mathcal{D}H_t|^2}{2}+\big(g\cos\alpha\,h-(u-\lambda_0)^2\big)\frac{|\mathcal{D}H_x|^2}{2}+\frac{g\cos\alpha}{2}h|\mathcal{D}H_y|^2\right]\,dx\,dy\\[4mm]
			\displaystyle \quad+\iint_\Omega\left(\frac{c_f}{h_+}|\mathcal{D}H_t|^2+g\sin\alpha\,\mathcal{D}H_x\mathcal{D}H_t+\frac{g\cos\alpha}{c_f}h_+^2|\mathcal{D}H_{ty}|^2\right)\,dx\,dy\\[4mm]
			\displaystyle \leq\frac{g\cos\alpha}{c_f}\iint_\Omega h^2\big[(u-\lambda_0)\mathcal{D}H_{xyy}-H_y\mathcal{D}U_{xy}\big]\mathcal{D}H_t\,dx\,dy\\[4mm]
			\displaystyle \quad-\iint_\Omega \mathcal{D}(2h_x^\gamma F+h^\gamma F_x)\mathcal{D}H_t\,dx\,dy+C(\epsilon+\delta^{1/2})N_j^2.
		\end{array}
	\end{align}
	
	Unlike the estimate with $\mathcal{D}H$, here we integrate the first
	integral by parts in $y$ to take advantage of the dissipation of
	$\mathcal{D}H_{ty}$:
	\begin{align} \label{DTP}
		\begin{array}{l}
			\displaystyle \iint_\Omega h^2\big[(u-\lambda_0)\mathcal{D}H_{xyy}-H_y\mathcal{D}U_{xy}\big]\mathcal{D}H_t\,dx\,dy\\[3mm]
			\displaystyle =-\iint_\Omega h^2\big[(u-\lambda_0)\mathcal{D}H_{xy}-H_y\mathcal{D}U_x\big]\mathcal{D}H_{ty}\,dx\,dy\\[3mm]
			\displaystyle \quad-\iint_\Omega\big[(h^2(u-\lambda_0))_y\mathcal{D}H_{xy}-(h^2H_y)_y\mathcal{D}U_x\big]\mathcal{D}H_t\,dx\,dy.
		\end{array}
	\end{align}
	By \eqref{PS2}, \eqref{HU-inf} and the Young inequality,
	\begin{align*}
		\displaystyle &\left|\iint_\Omega h^2\big[(u-\lambda_0)\mathcal{D}H_{xyy}-H_y\mathcal{D}U_{xy}\big]\mathcal{D}H_t\,dx\,dy\right|\\[3mm]
		\displaystyle &\leq C(\epsilon+\delta)(\|\mathcal{D}H_{xy}\|+\|\mathcal{D}U_x\|)(\|\mathcal{D}H_{ty}\|+\|\mathcal{D}H_t\|)\leq C(\epsilon+\delta)N_j^2.
	\end{align*}
	The last integral is estimated by \eqref{DR} as above. Consequently,
	integrating \eqref{DT} in time gives
	\begin{align} \label{DTB}
		\begin{array}{l}
			\displaystyle \left.\iint_\Omega\left[\frac{|\mathcal{D}H_t|^2}{2}
			+\big(g\cos\alpha\,h-(u-\lambda_0)^2\big)\frac{|\mathcal{D}H_x|^2}{2}
			+\frac{g\cos\alpha}{2}h|\mathcal{D}H_y|^2\right]\,dx\,dy\right|_0^t\\[4mm]
			\displaystyle \quad+\int_0^t\iint_\Omega\left(\frac{c_f}{h_+}|\mathcal{D}H_t|^2+g\sin\alpha\,\mathcal{D}H_x\mathcal{D}H_t
			+\frac{g\cos\alpha}{c_f}h_+^2|\mathcal{D}H_{ty}|^2\right)\,dx\,dy\,d\tau\\[3mm]
			\displaystyle \leq C\delta^{1/2}+C(\epsilon+\delta^{1/2})\int_0^t N_j^2\,d\tau.
		\end{array}
	\end{align}

	\medskip
	\noindent $\bullet$ \textit{Combination of the two estimates.}
	Adding $k$ times \eqref{DTB} and \eqref{DZB} together with the same $k$
	as in Lemma \ref{lem:H0}, and using \eqref{QC} and \eqref{HRHSB}, we
	deduce that 
	\begin{align} \label{DCB}
		\begin{array}{l}
			\displaystyle \|(\mathcal{D}H,\mathcal{D}H_t, \mathcal{D}\nabla H)\|^2+\int_0^t\|(\mathcal{D}H_t,\nabla \mathcal{D}H,\mathcal{D}H_{ty})\|^2\,d\tau\\[3mm]
			\displaystyle \leq C\|(\mathcal{D}H_0,\mathcal{D}\partial_t H_0,\mathcal{D}\nabla H_0)\|^2+C\delta^{1/2}
			+C(\epsilon+\delta^{1/2})\int_0^t N_j^2\,d\tau.
		\end{array}
	\end{align}
	Summing \eqref{DCB} over $\mathcal{D}\in\{\partial_x,\partial_y\}$, we
	obtain \eqref{LH1} by absorbing the terms involving $\nabla H_t$,
	$\nabla^2H$ and $\nabla H_{ty}$ on the right-hand side for
	$\epsilon+\delta^{1/2}$ sufficiently small.
\end{proof}
\hspace*{\fill}

\subsection{The second-order and additional transverse estimates for \texorpdfstring{$H$}{H}}\label{sec:H2S}
\hspace*{\fill}\\

\begin{lem}[The second spatial derivatives and the extra transverse derivative]\label{lem:H2}
	There exists a positive constant $C$ such that for $0\leq t\leq T$,
	\begin{align} \label{LH2}
		\begin{array}{l}
			\displaystyle \|(\nabla^2H,\nabla^2H_t,\nabla^3H,\nabla^2H_{yy})\|^2+\int_0^t\|(\nabla^2H_t,\nabla^3H,\nabla^2H_{ty},\nabla^3H_y)\|^2\,d\tau\\[4mm]
			\displaystyle \le C\|(\nabla^2H_0,\nabla^2\partial_t H_0,\nabla^3H_0,\nabla^2\partial_y^2 H_0)\|^2+C\delta^{1/2}\\[2mm]
			\displaystyle \quad+C(\epsilon+\delta^{1/2})\int_0^t\|(\sqrt{h_x^{\gamma}}H,H_t,\nabla H,\nabla H_t,\nabla^2H)\|^2\,d\tau\\[2mm]
			\displaystyle \quad+C(\epsilon+\delta^{1/2})\int_0^t\|(\sqrt{h_x^{\gamma}}U,U_t,\nabla U,\nabla U_t,\nabla^2U,\nabla^2U_t,\nabla^3U)\|^2\,d\tau.
		\end{array}
	\end{align}
\end{lem}

\begin{proof}
	Let $\mathcal{D}\in\{\partial_{xx},\partial_{xy},\partial_{yy}\}$.
	Applying the preceding estimates with $j=2$ gives \eqref{DZB} and
	\eqref{DTB} for the multipliers $\mathcal{D}H$ and $\mathcal{D}H_t$,
	respectively. We now derive an additional estimate in the transverse
	direction to control $\nabla \mathcal{D}H_y$ without requiring a
	higher-order time derivative at the endpoints.

	\medskip
	\noindent $\bullet$ \textit{The multiplier $\mathcal{D}H_y$.}
	Differentiating \eqref{DC} once in $y$ and multiplying by
	$\mathcal{D}H_y$ is equivalent, after integration by parts in $y$, to
	multiplying \eqref{DC} by $-\mathcal{D}H_{yy}$. Using the product rule
	in the latter identity, we have
	\begin{align} \label{YB}
		\begin{array}{l}
			\displaystyle -(\mathcal{D}H_t\mathcal{D}H_{yy})_t+(\mathcal{D}H_t\mathcal{D}H_{ty})_y-|\mathcal{D}H_{ty}|^2-\left(\frac{c_f}{h}\mathcal{D}H_t\mathcal{D}H_y\right)_y\\[3mm]
			\displaystyle +\left(\frac{c_f}{2h}|\mathcal{D}H_y|^2\right)_t+\frac{c_fh_t}{2h^2}|\mathcal{D}H_y|^2-\frac{c_fh_y}{h^2}\mathcal{D}H_t\mathcal{D}H_y\\[3mm]
			\displaystyle -\left[\left(2g\sin\alpha-\frac{c_f\lambda_0}{h}\right)\mathcal{D}H_x\mathcal{D}H_y\right]_y+\left[\left(g\sin\alpha-\frac{c_f\lambda_0}{2h}\right)|\mathcal{D}H_y|^2\right]_x\\[3mm]
			\displaystyle -\frac{c_f\lambda_0h_x}{2h^2}|\mathcal{D}H_y|^2+\frac{c_f\lambda_0h_y}{h^2}\mathcal{D}H_x\mathcal{D}H_y-[2(u-\lambda_0)\mathcal{D}H_{tx}\mathcal{D}H_y]_y+[2(u-\lambda_0)\mathcal{D}H_{ty}\mathcal{D}H_y]_x\\[3mm]
			\displaystyle +2u_y\mathcal{D}H_{tx}\mathcal{D}H_y-2u_x\mathcal{D}H_{ty}\mathcal{D}H_y-2(u-\lambda_0)\mathcal{D}H_{ty}\mathcal{D}H_{xy}\\[3mm]
			\displaystyle +\left[\big(g\cos\alpha\,h-(u-\lambda_0)^2\big)\mathcal{D}H_x\mathcal{D}H_{yy}\right]_x-\left[\big(g\cos\alpha\,h-(u-\lambda_0)^2\big)\mathcal{D}H_x\mathcal{D}H_{xy}\right]_y\\[3mm]
			\displaystyle +\big(g\cos\alpha\,h-(u-\lambda_0)^2\big)|\mathcal{D}H_{xy}|^2+g\cos\alpha\,h|\mathcal{D}H_{yy}|^2\\[3mm]
			\displaystyle -\big(g\cos\alpha\,h-(u-\lambda_0)^2\big)_x\mathcal{D}H_x\mathcal{D}H_{yy}+\big(g\cos\alpha\,h-(u-\lambda_0)^2\big)_y\mathcal{D}H_x\mathcal{D}H_{xy}\\[3mm]
			\displaystyle +\left(\frac{g\cos\alpha}{2c_f}h^2|\mathcal{D}H_{yy}|^2\right)_t+\frac{g\cos\alpha}{c_f}\left(hh_t|\mathcal{D}H_{yy}|^2+\partial_t([\mathcal{D}\partial_y,h^2]H_y)\mathcal{D}H_{yy}\right)\\[3mm]
			\displaystyle =-\frac{g\cos\alpha}{c_f}h^2(u-\lambda_0)\mathcal{D}H_{xyy}\mathcal{D}H_{yy}+\frac{g\cos\alpha}{c_f}h^2H_y\mathcal{D}U_{xy}\mathcal{D}H_{yy}\\[3mm]
			\displaystyle \quad+\mathcal{D}(2h_x^\gamma F+h^\gamma F_x)\mathcal{D}H_{yy}-R_{\mathcal{D}}\mathcal{D}H_{yy}.
		\end{array}
	\end{align}
	The time-boundary term has been written as
	$-(\mathcal{D}H_t\mathcal{D}H_{yy})_t$ to avoid an endpoint norm of
	$\mathcal{D}H_{ty}$. For the mixed time and transverse derivative, we
	have used
	$\mathcal{D}\partial_y(h^2H_y)=h^2\mathcal{D}H_{yy}+[\mathcal{D}\partial_y,h^2]H_y$.
	In addition to \eqref{DB}, we have
	\begin{align*}
		\displaystyle \|\partial_t([\mathcal{D}\partial_y,h^2]H_y)\|\leq C(\epsilon+\delta^{1/2})N_2
	\end{align*}
	by the Leibniz rule, \eqref{TD} and \eqref{SL}-\eqref{SL2}. The highest
	time derivative occurs with the small factor $H_y$ in
	$2hH_y\mathcal{D}H_{ty}$. Products such as $H_{xx}H_{tyy}$ are bounded
	by the $L^4$ inequality in \eqref{SL}.

	Integrating \eqref{YB} over $\Omega$, the total spatial derivatives and
	the term involving $F$ vanish by periodicity and integration by parts.
	The bounds \eqref{HRHSB}, \eqref{HU-inf} and \eqref{TD} allow us to
	replace the coefficients of $|\mathcal{D}H_{xy}|^2$ and
	$|\mathcal{D}H_{yy}|^2$ by $g\cos\alpha\,h_+$, with errors bounded by
	$C(\epsilon+\delta^{1/2})N_2^2$. Hence, by \eqref{DB},
	\begin{align} \label{DYB}
		\begin{array}{l}
			\displaystyle \frac{d}{dt}\iint_\Omega\left(-\mathcal{D}H_t\mathcal{D}H_{yy}+\frac{c_f}{2h}|\mathcal{D}H_y|^2+\frac{g\cos\alpha}{2c_f}h^2|\mathcal{D}H_{yy}|^2\right)\,dx\,dy\\[4mm]
			\displaystyle \quad+\iint_\Omega\left(g\cos\alpha\,h_+|\nabla\mathcal{D}H_y|^2-|\mathcal{D}H_{ty}|^2\right)\,dx\,dy\\[4mm]
			\displaystyle \leq-\frac{g\cos\alpha}{c_f}\iint_\Omega h^2(u-\lambda_0)\mathcal{D}H_{xyy}\mathcal{D}H_{yy}\,dx\,dy\\[3mm]
			\displaystyle \quad+\frac{g\cos\alpha}{c_f}\iint_\Omega h^2H_y\mathcal{D}U_{xy}\mathcal{D}H_{yy}\,dx\,dy+C(\epsilon+\delta^{1/2})N_2^2.
		\end{array}
	\end{align}
	
	For the first integral on the right, integration by parts in $x$ yields
	\begin{align*}
		\displaystyle &-\frac{g\cos\alpha}{c_f}\iint_\Omega h^2(u-\lambda_0)\mathcal{D}H_{xyy}\mathcal{D}H_{yy}\,dx\,dy\\[1mm]
		\displaystyle &=\frac{g\cos\alpha}{2c_f}\iint_\Omega(h^2(u-\lambda_0))_x|\mathcal{D}H_{yy}|^2\,dx\,dy\leq C(\epsilon+\delta)\|\mathcal{D}H_{yy}\|^2.
	\end{align*}
	The second integral contains four spatial derivatives of $U$, 
	which cannot be estimated directly from the a priori bound \eqref{APA}. 
	Applying $\mathcal{D}\partial_y$ to \eqref{UxR} gives
	\begin{align} \label{DUR}
		\begin{array}{l}
			\displaystyle \mathcal{D}U_{xy}=\frac{g\cos\alpha}{c_f}h\mathcal{D}H_{yyy}+\frac{g\cos\alpha}{c_f}[\mathcal{D}\partial_y,h]H_{yy}\\[3mm]
			\displaystyle \qquad\qquad+\mathcal{D}\partial_y\left[\frac{-H_t+(\lambda_0-u^\gamma)H_x-u_x^\gamma H-h_xU}{h}+\frac{2g\cos\alpha}{c_f}H_y^2\right].
		\end{array}
	\end{align}
	The last two terms are bounded in $L^2$ by $CN_2$, since the highest
	time derivative is $\mathcal{D}H_{ty}$ and the fourth spatial
	derivatives of $H$ contain at least one $y$-derivative. Substituting
	\eqref{DUR} into the second integral in \eqref{DYB} and integrating the
	fifth-order term by parts in $y$, we obtain
	\begin{align} \label{HX5C}
		\begin{array}{l}
			\displaystyle \frac{g\cos\alpha}{c_f}\iint_\Omega h^2H_y\mathcal{D}U_{xy}\mathcal{D}H_{yy}\,dx\,dy\\[4mm]
			\displaystyle =-\frac{g^2\cos^2\alpha}{2c_f^2}\iint_\Omega(h^3H_y)_y|\mathcal{D}H_{yy}|^2\,dx\,dy\\[4mm]
			\displaystyle \quad+\frac{g\cos\alpha}{c_f}\iint_\Omega h^2H_y\left(\mathcal{D}U_{xy}-\frac{g\cos\alpha}{c_f}h\mathcal{D}H_{yyy}\right)\mathcal{D}H_{yy}\,dx\,dy\\[4mm]
			\displaystyle \leq C\|(h^3H_y)_y\|_{L^\infty}\|\mathcal{D}H_{yy}\|^2+C\|H_y\|_{L^\infty}N_2\|\mathcal{D}H_{yy}\|\leq C\epsilon N_2^2,
		\end{array}
	\end{align}
	where \eqref{HU-inf} is used in the last inequality. This eliminates the
	apparent loss of a transverse derivative.
	For the mixed term in the energy, positivity of $h(t,x,y)$ and the Young
	inequality give
	\begin{align*}
		\displaystyle \left|\iint_\Omega \mathcal{D}H_t\mathcal{D}H_{yy}\,dx\,dy\right|
		\leq\frac{g\cos\alpha\,h_-^2}{16c_f}\|\mathcal{D}H_{yy}\|^2+C\|\mathcal{D}H_t\|^2.
	\end{align*}
	Integrating \eqref{DYB} in time and using the above estimates, we
	conclude
	\begin{align} \label{HYB}
		\begin{array}{l}
			\displaystyle \|(\mathcal{D}H_y,\mathcal{D}H_{yy})\|^2+\int_0^t\|\nabla \mathcal{D}H_y\|^2\,d\tau\\[3mm]
			\displaystyle \leq C\|(\mathcal{D}\partial_y H_0,\mathcal{D}\partial_y^2 H_0,\mathcal{D}\partial_t H_0)\|^2+C\left(\|\mathcal{D}H_t\|^2+\int_0^t\|\mathcal{D}H_{ty}\|^2\,d\tau\right)\\[3mm]
			\displaystyle \quad+C(\epsilon+\delta^{1/2})\int_0^t N_2^2\,d\tau.
		\end{array}
	\end{align}

	\medskip
	\noindent $\bullet$ \textit{Combination of the estimates.}
	Adding a sufficiently small fixed multiple of \eqref{HYB} to \eqref{DCB}
	for $\mathcal{D}\in\{\partial_{xx},\partial_{xy},\partial_{yy}\}$ with
	$j=2$ absorbs the endpoint term $\|\mathcal{D}H_t\|^2$ and the integral
	of $\|\mathcal{D}H_{ty}\|^2$. Summing over
	$\mathcal{D}\in\{\partial_{xx},\partial_{xy},\partial_{yy}\}$ and
	choosing $\epsilon+\delta^{1/2}$ sufficiently small, we absorb the
	highest-order depth terms in $N_2^2$ and obtain \eqref{LH2}.
\end{proof}
\hspace*{\fill}

The additional transverse derivatives in Lemma \ref{lem:H2} supply the terms
required to recover $U_{xxx}$ to estimate the velocity. Combining the three
estimates for $H$ in Lemmas \ref{lem:H0}-\ref{lem:H2} gives
\begin{align} \label{HT}
	\begin{array}{l}
		\displaystyle \|H\|_3^2+\|H_t\|_2^2+\|\nabla^2H_{yy}\|^2\\[2mm]
		\displaystyle \quad +\int_0^t\left(\|\sqrt{h_x^{\gamma}}H\|^2+\|H_t\|_2^2+\|\nabla H\|_2^2+\|\nabla^2H_{ty}\|^2+\|\nabla^3H_y\|^2\right)\,d\tau\\[4mm]
		\displaystyle \le C\big(\|H_0\|_3^2+\|\partial_t H_0\|_2^2+\|\nabla^2\partial_y^2 H_0\|^2\big)+C\delta^{1/3}\\[2mm]
		\displaystyle \quad+C(\epsilon+\delta^{1/2})\int_0^t\left(\|\sqrt{h_x^{\gamma}}U\|^2+\|U_t\|_2^2+\|\nabla U\|_2^2\right)\,d\tau.
	\end{array}
\end{align}
\hspace*{\fill}

\subsection{The velocity estimate}
\hspace*{\fill}\\

\begin{lem}[The velocity estimate]\label{lem:U}
	There exists a positive constant $C$ such that for $0\leq t\leq T$,
	\begin{align} \label{LU}
		\begin{array}{l}
			\displaystyle \|U\|_3^2+\|U_t\|_2^2+\int_0^t\left(\|\sqrt{h_x^{\gamma}}U\|^2+\|U_t\|_2^2+\|\nabla U\|_2^2\right)\,d\tau\\[4mm]
			\displaystyle \le C\big(\|U_0\|_3^2+\|\partial_t U_0\|_1^2\big)+C\delta+C\big(\|H\|_3^2+\|H_t\|_2^2+\|H_{xxyy}\|^2\big)\\[2mm]
			\displaystyle \quad+C\int_0^t\left(\|\sqrt{h_x^{\gamma}}H\|^2+\|H_t\|_2^2+\|\nabla H\|_2^2+\|\nabla^3H_y\|^2\right)\,d\tau.
		\end{array}
	\end{align}
\end{lem}

\begin{proof}
	We rewrite the second equation in \eqref{PC2} as
	\begin{align} \label{URt}
		\displaystyle U_t+(u-\lambda_0)U_x-\frac{g\cos\alpha}{c_f}hH_yU_y+\frac{c_f}{h}U=-u_x^\gamma U-g\cos\alpha\,H_x+\frac{g\sin\alpha}{h}H+F.
	\end{align}

	\medskip
	\noindent $\bullet$ \textit{The multiplier $\mathcal{D}U$.}
	Let $\mathcal{D}$ be a first or second spatial derivative, a derivative
	in $t$ of order one with at most one additional spatial derivative, or a
	third spatial derivative containing at least one $y$-derivative.
	Applying $\mathcal{D}$ to \eqref{URt} and multiplying by $\mathcal{D}U$,
	we obtain
	\begin{align} \label{UVI}
		\begin{array}{l}
			\displaystyle \left(\frac{|\mathcal{D}U|^2}{2}\right)_t+\left((u-\lambda_0)\frac{|\mathcal{D}U|^2}{2}\right)_x-\frac{g\cos\alpha}{2c_f}\left(hH_y|\mathcal{D}U|^2\right)_y\\[3mm]
			\displaystyle \quad+\left(\frac{c_f}{h}-\frac{u_x}{2}+\frac{g\cos\alpha}{2c_f}(hH_y)_y\right)|\mathcal{D}U|^2\\[3mm]
			\displaystyle =\mathcal{D}\left(-u_x^\gamma U-g\cos\alpha\,H_x+\frac{g\sin\alpha}{h}H+F\right)\mathcal{D}U\\[3mm]
			\displaystyle \quad+\left(-[\mathcal{D},u]U_x+\frac{g\cos\alpha}{c_f}[\mathcal{D},hH_y]U_y-\left[\mathcal{D},\frac{c_f}{h}\right]U\right)\mathcal{D}U.
		\end{array}
	\end{align}
	By \eqref{HRHSB} and \eqref{HU-inf}, the coefficient of
	$|\mathcal{D}U|^2$ on the left-hand side is bounded below by
	$c_f/(2h_+)$ if $\epsilon+\delta^{1/2}$ is sufficiently small.
	Integrating \eqref{UVI} over $\Omega$ and using periodicity and
	integration by parts in $x$, we have
	\begin{align} \label{UVB}
		\begin{array}{l}
			\displaystyle \frac{1}{2}\frac{d}{dt}\|\mathcal{D}U\|^2+\frac{c_f}{2h_+}\|\mathcal{D}U\|^2\\[3mm]
			\displaystyle \leq\iint_\Omega \mathcal{D}\left(-u_x^\gamma U-g\cos\alpha\,H_x+\frac{g\sin\alpha}{h}H+F\right)\mathcal{D}U\,dx\,dy\\[4mm]
			\displaystyle \quad+\iint_\Omega\left(-[\mathcal{D},u]U_x+\frac{g\cos\alpha}{c_f}[\mathcal{D},hH_y]U_y-\left[\mathcal{D},\frac{c_f}{h}\right]U\right)\mathcal{D}U\,dx\,dy.
		\end{array}
	\end{align}
	We estimate these integrals according to the order of $\mathcal{D}$.

	For $\mathcal{D}\in\{\partial_t,\partial_x,\partial_y\}$, we use
	\eqref{WPY}, \eqref{TD} and the Sobolev inequalities
	\eqref{SL}-\eqref{SL2} to bound the commutator and profile products. The
	differentiated residual satisfies
	$\int_0^t\|\mathcal{D}F\|^2\,d\tau\leq C\delta$ by \eqref{F},
	\eqref{PS2} and \eqref{hgD}-\eqref{hgI}. Integrating \eqref{UVB} over
	time, using the Young inequality with a fixed fraction of the relaxation
	dissipation and summing over these derivatives, we obtain
	\begin{align} \label{U1B}
		\begin{array}{l}
			\displaystyle \|(U_t,\nabla U)\|^2+\int_0^t\|(U_t,\nabla U)\|^2\,d\tau\\[2mm]
			\displaystyle \le C\|(\partial_t U_0,\nabla U_0)\|^2+C\delta+C(\epsilon+\delta^{1/2})\int_0^t\left(\|\sqrt{h_x^{\gamma}}U\|^2+\|\nabla U_t\|^2+\|\nabla^2U\|^2\right)\,d\tau\\[2mm]
			\displaystyle \quad+C\int_0^t\left(\|\sqrt{h_x^{\gamma}}H\|^2+\|H_t\|_1^2+\|\nabla H\|_1^2\right)\,d\tau.
		\end{array}
	\end{align}
	
	For
	$\mathcal{D}\in\{\partial_{tx},\partial_{ty},\partial_{xx},\partial_{xy},\partial_{yy}\}$,
	the mixed derivatives of the transverse transport coefficient are
	estimated without derivatives of $U_t$ beyond order two. For example,
	\begin{align*}
		\displaystyle \left|\frac{g\cos\alpha}{c_f}\iint_\Omega(hH_y)_{tx}U_yU_{tx}\,dx\,dy\right|\leq C\epsilon\big(\|H_t\|_2+\|\nabla H\|_2\big)\|U_{tx}\|.
	\end{align*}
	The other products in \eqref{UVB} are bounded by \eqref{SL}-\eqref{SL2}
	and \eqref{WPY}; the terms involving the differentiated $F$ again
	contributes at most $C\delta$ by \eqref{PS2} and \eqref{hgD}.
	Integrating over time and summing over these derivatives yields
	\begin{align} \label{U2B}
		\begin{array}{l}
			\displaystyle \|(\nabla U_t,\nabla^2U)\|^2+\int_0^t\|(\nabla U_t,\nabla^2U)\|^2\,d\tau\\[4mm]
			\displaystyle \le C\|(\nabla\partial_t U_0,\nabla^2U_0)\|^2+C\delta\\[2mm]
			\displaystyle \quad+C(\epsilon+\delta^{1/2})\int_0^t\left(\|\sqrt{h_x^{\gamma}}U\|^2+\|U_t\|^2+\|\nabla U\|^2+\|\nabla^2U_t\|^2+\|\nabla^3U\|^2\right)\,d\tau\\[3mm]
			\displaystyle \quad+C\int_0^t\left(\|\sqrt{h_x^{\gamma}}H\|^2+\|H_t\|_2^2+\|\nabla H\|_2^2\right)\,d\tau.
		\end{array}
	\end{align}

	For $\mathcal{D}\in\{\partial_{xxy},\partial_{xyy},\partial_{yyy}\}$,
	the highest derivatives of $H$ in \eqref{UVB} occur in $\mathcal{D}H_x$
	and $\mathcal{D}(hH_y)U_y$. In particular, taking
	$\mathcal{D}=\partial_{xxy}$ and using \eqref{HU-inf} and the Young
	inequality, we have
	\begin{align} \label{U3S}
		\begin{array}{l}
			\displaystyle \left|g\cos\alpha\iint_\Omega H_{xxxy}U_{xxy}\,dx\,dy\right| \le \frac{c_f}{8h_+}\|U_{xxy}\|^2+C\|H_{xxxy}\|^2,\\[4mm]
			\displaystyle \left|\frac{g\cos\alpha}{c_f}\iint_\Omega\partial_x^2\partial_y(hH_y)U_yU_{xxy}\,dx\,dy\right| \le C\epsilon\big(\|\nabla H\|_2^2+\|\nabla^3H_y\|^2+\|U_{xxy}\|^2\big).
		\end{array}
	\end{align}
	The fourth derivatives of $H$ in these terms all contain a
	$y$-derivative and are controlled by the dissipation of $\nabla^3H_y$.
	Since $\mathcal{D}F=0$, integrating \eqref{UVB} over time and summing
	over the three transverse derivatives gives
	\begin{align} \label{U3B}
		\begin{array}{l}
			\displaystyle \|\nabla^2 U_y\|^2+\int_0^t\|(U_{xxy},U_{xyy},U_{yyy})\|^2\,d\tau\\[3mm]
			\displaystyle \le C\|\nabla^2\partial_y U_0\|^2+C(\epsilon+\delta^{1/2})\int_0^t\left(\|\sqrt{h_x^{\gamma}}U\|^2+\|\nabla U\|_1^2+\|U_{xxx}\|^2\right)\,d\tau\\[3mm]
			\displaystyle \quad+C\int_0^t\left(\|\sqrt{h_x^{\gamma}}H\|^2+\|\nabla H\|_2^2+\|\nabla^3H_y\|^2\right)\,d\tau.
		\end{array}
	\end{align}

	\medskip
	\begin{samepage}
	\noindent $\bullet$ \textit{Recovery of $\nabla^2U_t$ and $U_{xxx}$.}
	Taking two spatial derivatives of \eqref{URt}, solving for $\nabla^2U_t$
	and using \eqref{APA}-\eqref{TD} and \eqref{SL}-\eqref{SL2} and
	integrating over time, we have
	\begin{align} \label{UtR}
		\begin{array}{l}
			\displaystyle \|\nabla^2U_t\|^2+\int_0^t\|\nabla^2 U_t\|^2\,d\tau\\[3mm]
			\displaystyle \le C\delta+C\left(\|\nabla^2U\|^2+\|\nabla^3U\|^2+\int_0^t(\|\nabla^2U\|^2+\|\nabla^3U\|^2)\,d\tau\right)\\[3mm]
			\displaystyle \quad+C(\epsilon+\delta^{1/2})\left(\|U\|_2^2+\int_0^t\big(\|\sqrt{h_x^{\gamma}}U\|^2+\|\nabla U\|_1^2\big)\,d\tau\right)\\[3mm]
			\displaystyle \quad+C\left(\|H\|_3^2+\int_0^t\left(\|\sqrt{h_x^{\gamma}}H\|^2+\|\nabla H\|_2^2\right)\,d\tau\right).
		\end{array}
	\end{align}
	\end{samepage}
	Here the fixed-coefficient terms involving $\nabla^2U$ arise from the
	relaxation term and are controlled by \eqref{U2B}. The transverse
	product $\nabla^2(hH_yU_y)$ requires only third spatial derivatives of
	$(H,U)$.
	To recover the pure longitudinal derivative $U_{xxx}$, we differentiate
	\eqref{UxR} twice in $x$ and obtain
	\begin{align} \label{UxxR}
		\begin{array}{l}
			\displaystyle \|U_{xxx}\|^2+\int_0^t\|U_{xxx}\|^2\,d\tau\\[3mm]
			\displaystyle \le C(\epsilon+\delta^{1/2})\bigg(\|U\|_2^2+\int_0^t\big(\|\sqrt{h_x^{\gamma}}U\|^2+\|\nabla U\|_1^2\big)\,d\tau\bigg)\\[5mm]
			\displaystyle \quad+C\left(\|H\|_3^2+\|H_t\|_2^2+\|H_{xxyy}\|^2\right)\\[3mm]
			\displaystyle \quad+C\int_0^t\left(\|\sqrt{h_x^{\gamma}}H\|^2+\|H_t\|_2^2+\|\nabla H\|_2^2+\|H_{xxyy}\|^2\right)\,d\tau.
		\end{array}
	\end{align}
	The fourth derivative $H_{xxyy}$ in this estimate is precisely one of
	the terms controlled by Lemma \ref{lem:H2}.

	\medskip
	\noindent $\bullet$ \textit{The multipliers $U$ and $h_x^\gamma U$.}
	The undifferentiated velocity is estimated algebraically, rather than by
	integrating its unweighted relaxation dissipation over time. Multiplying
	\eqref{URt} by $U$, we have
	\begin{align*}
		\begin{array}{l}
			\displaystyle \frac{c_f}{h}U^2=-U_tU-(u-\lambda_0)U_xU+\frac{g\cos\alpha}{c_f}hH_yU_yU\\[2mm]
			\displaystyle \quad-u_x^\gamma U^2-g\cos\alpha\,H_xU+\frac{g\sin\alpha}{h}HU+FU.
		\end{array}
	\end{align*}
	Integrating over $\Omega$ at a fixed time and then using the same
	identity multiplied by $h_x^\gamma$ for the time-integrated estimate, we
	absorb the products containing $U$ by the Young inequality. In the
	weighted estimate, the positivity and boundedness of $h_x^\gamma$ and
	\eqref{HRHSB} give
	\begin{align*}
		\displaystyle \iint_\Omega h_x^\gamma U^2\,dx\,dy\leq C\iint_\Omega h_x^\gamma\left(U_t^2+|\nabla U|^2+H_x^2+H^2+F^2\right)\,dx\,dy.
	\end{align*}
	Note that by \eqref{F} and \eqref{hgD}-\eqref{hgI},
	\begin{align*}
		\displaystyle \iint_\Omega F^2\,dx\,dy+\int_0^t\iint_\Omega h_x^\gamma F^2\,dx\,dy\,d\tau\leq C\delta^2+C\int_0^t\|h_x^\gamma\|_{L^3(\mathbb R)}^3\,d\tau\leq C\delta^2.
	\end{align*}
	Combining the fixed-time and weighted estimates yields
	\begin{align} \label{UZB}
		\begin{array}{l}
			\displaystyle \|U\|^2+\int_0^t\|\sqrt{h_x^{\gamma}}U\|^2\,d\tau\\[3mm]
			\displaystyle \le C\delta+C\left(\|(U_t,\nabla U)\|^2+\int_0^t\|(U_t,\nabla U)\|^2\,d\tau\right)\\[3mm]
			\displaystyle \quad+C\left(\|H(t)\|_1^2+\int_0^t\left(\|\sqrt{h_x^{\gamma}}H\|^2+\|\nabla H\|^2\right)\,d\tau\right).
		\end{array}
	\end{align}

	\medskip
	\noindent $\bullet$ \textit{Combination of the estimates.}
	Substituting the recovery estimates \eqref{UtR}-\eqref{UxxR} into
	\eqref{U1B}-\eqref{U3B}, and using \eqref{UZB} for the zero-order
	velocity, we combine the estimates with sufficiently large fixed weights
	on the lower-order inequalities. The terms with coefficient
	$C(\epsilon+\delta^{1/2})$ are then absorbed for $\epsilon+\delta^{1/2}$
	sufficiently small. This gives \eqref{LU}.
\end{proof}
\hspace*{\fill}

\subsection{Completion of the a priori estimate}
\hspace*{\fill}\\ 

\begin{proof}[Proof of Proposition \ref{prop:A}]
A sufficiently small fixed multiple of \eqref{LU}, added to \eqref{HT},
gives
\begin{align} \label{AET}
	\begin{array}{l}
		\displaystyle \|(H,U)\|_3^2+\|(H_t,U_t)\|_2^2+\|\nabla^2H_{yy}\|^2\\[3mm]
		\displaystyle \quad+\int_0^t\left(\|\sqrt{h_x^{\gamma}}(H,U)\|^2+\|\nabla(H,U)\|_2^2+\|(H_t,U_t)\|_2^2+\|\nabla^3H_y\|^2+\|\nabla^2H_{ty}\|^2\right)\,d\tau\\[5mm]
		\displaystyle \le C\big(\|(H_0,U_0)\|_3^2+\|(\partial_t H_0,\partial_t U_0)\|_2^2+\|\nabla^2\partial_y^2 H_0\|^2\big)+C\delta^{1/3}.
	\end{array}
\end{align}
By \eqref{TD} at $t=0$, the initial time derivatives satisfy
\begin{align} \label{ItB}
	\begin{array}{l}
		\displaystyle \|\partial_t H_0\|_2^2 \le C\big(\|(H_0,U_0)\|_3^2+\|\nabla^2\partial_y^2 H_0\|^2\big),\\[2mm]
		\displaystyle \|\partial_t U_0\|_2^2 \le C\|(H_0,U_0)\|_3^2+C\delta^2.
	\end{array}
\end{align}
Substitution into \eqref{AET} proves the claimed a priori estimate in terms
of the spatial initial data alone.
\end{proof}
\hspace*{\fill}

\noindent{\bf Acknowledgments:}
The author would like to thank Professor Yi Wang (AMSS, Chinese Academy of
Sciences) for suggesting this problem.
We sincerely appreciate the reviewers' valuable comments and suggestions,
which help us to improve the quality of our manuscript.
\smallskip
\section*{Appendix}

\subsection*{Appendix A. Derivation of the two-dimensional shallow water model}
\hspace*{\fill}\\

In this appendix, we briefly outline the derivation of the two-dimensional
shallow water equations \eqref{SW} from the three-dimensional
incompressible Euler equations. The derivation is based on the shallow water
and hydrostatic approximation, together with a depth-uniform velocity
assumption
and a phenomenological bottom-friction closure(see
\cite{Brutsaert05,Vreugdenhil94}).

We consider an incompressible fluid flowing over a fixed plane inclined
at an angle $\alpha$ to the horizontal. Let $(x,y,z)$ denote
a Cartesian coordinate system,
where $x$ is directed downslope along the inclined bottom,
$y$ is parallel to the bottom in the transverse direction,
and $z$ is normal to the bottom and points into the fluid. The fluid
occupies the domain
\begin{align*}
	\displaystyle \Omega(t)=\left\{(x,y,z):(x,y)\in\mathbb R^2,\ 0<z<h(x,y,t)\right\},
\end{align*}
where $h(x,y,t)$ is the water depth measured in the direction normal to the
bottom.
The three-dimensional incompressible fluid subject to gravity is governed by
\begin{subequations} \label{E3D}
	\begin{align}
		\displaystyle &u_x+v_y+w_z=0, \label{equ:I}\\[2mm]
		\displaystyle &u_t+uu_x+vu_y+wu_z=-\dfrac{1}{\rho}p_x+g\sin\alpha, \label{equ:down}\\[2mm]
		\displaystyle &v_t+uv_x+vv_y+wv_z=-\dfrac{1}{\rho}p_y, \label{equ:T}\\[2mm]
		\displaystyle &w_t+uw_x+vw_y+ww_z=-\dfrac{1}{\rho}p_z-g\cos\alpha. \label{equ:nor}
	\end{align}
\end{subequations}
Here, $\rho$ is the constant fluid density, $p$ is the gauge pressure,
and $g$ is the gravitational acceleration.

The impermeability condition at the bottom and the kinematic
and atmospheric pressure conditions at the free surface are
\begin{align} \label{IK}
	\displaystyle w=0\quad (z=0),\qquad w=h_t+uh_x+vh_y,\quad p=0\quad (z=h).
\end{align}
Since the shallow water approximation neglects the vertical acceleration,
the vertical momentum equation \eqref{equ:nor} reduces to the hydrostatic
balance
\begin{align*}
	\displaystyle p_z=-\rho g\cos\alpha.
\end{align*}
Together with atmospheric pressure condition \eqref{IK},
it gives the hydrostatic pressure
\begin{align*}
	\displaystyle p=\rho g\cos\alpha(h-z),
\end{align*}
and depth-integrated hydrostatic pressure
\begin{align*}
	\displaystyle \frac{1}{\rho}\int_0^h p\,dz=\frac{1}{2}g\cos\alpha\,h^2.
\end{align*}

Integrating the incompressibility equation \eqref{equ:I} over
$0<z<h(x,y,t)$,
and using the bottom and free-surface kinematic boundary
conditions \eqref{IK}, yields
\begin{align} \label{equ:DI}
	\displaystyle h_t+\frac{\partial}{\partial x}\left(\int_0^h u\,dz\right) +\frac{\partial}{\partial y}\left(\int_0^h v\,dz\right)=0.
\end{align}
Since we assume that the horizontal velocity components to the bottom are
approximately
uniform in the normal direction, namely,
\begin{align*}
	\displaystyle u(x,y,z,t)\approx u(x,y,t),\qquad v(x,y,z,t)\approx v(x,y,t),
\end{align*}
the depth-integrated continuity equation \eqref{equ:DI} can be represented
as
\begin{align*}
	\displaystyle h_t+(hu)_x+(hv)_y=0.
\end{align*}
Applying the same procedure to the other two momentum equations
\eqref{equ:down}
and \eqref{equ:T} yields the shallow water equations without bottom friction
in the conservative form
\begin{align} \label{equ:WF}
	\begin{array}{l}
		\displaystyle h_t+(hu)_x+(hv)_y=0,\\[2mm]
		\displaystyle (hu)_t+\left(hu^2+\dfrac{1}{2}g\cos\alpha\,h^2\right)_x+(huv)_y=g\sin\alpha\,h,\\[2mm]
		\displaystyle (hv)_t+(huv)_x+\left(hv^2+\dfrac{1}{2}g\cos\alpha\,h^2\right)_y=0.
	\end{array}
\end{align}

Finally, the viscous effects generated near the bottom are
incorporated phenomenologically
through a linear depth-averaged friction law. Specifically,
we take the resisting bottom stress per unit density to be
\begin{align*}
	\displaystyle \frac{\boldsymbol{\tau}_b}{\rho}=c_f(u,v),\qquad c_f>0,
\end{align*}
which contributes the momentum source term $-c_f(u,v)$.
Adding this contribution to \eqref{equ:WF},
we arrive at the two-dimensional shallow water model \eqref{SW}.
\\ 

\subsection*{Appendix B. Chapman-Enskog expansion}
\hspace*{\fill}\\

Below, we will use the Chapman-Enskog expansion to derive
the scalar equation \eqref{SW-CE}. First,
by using the depth-integrated continuity equation in the
modified shallow water system \eqref{MSW},
we rewrite the downslope momentum equation as
\begin{align} \label{AB-mome}
	\displaystyle u_t+u\,u_x+g\cos\alpha\,h_x=\frac{g\cos\alpha}{2c_f}(h^2)_y\, u_y-c_f\frac{u}{h}+g\sin\alpha,
\end{align}
from the relaxation of which the leading-order equilibrium velocity is given
by
\begin{align} \label{AB-EV}
	\displaystyle u^{(0)}=\frac{g\sin\alpha}{c_f}h.
\end{align}
To account for the nonequilibrium effects,
we further introduce a first-order correction $u^{(1)}$
to the equilibrium velocity
\begin{align} \label{AB-U}
	\displaystyle u=u^{(0)}+u^{(1)}.
\end{align}
Plugging \eqref{AB-U} into the momentum equation in \eqref{AB-mome},
neglecting the higher-order approximations,
we obtain the first-order correction satisfying
\begin{align*}
	\displaystyle u^{(1)}=-\dfrac{h}{c_f}\left(u_t^{(0)}+u^{(0)}u_x^{(0)} +g\cos\alpha\,h_x\right),
\end{align*}
which together with the equilibrium velocity \eqref{AB-EV} yields
\begin{align*}
	\displaystyle u^{(1)}=-\dfrac{h}{c_f}\left(\dfrac{g\sin\alpha}{c_f}h_t+ \dfrac{g^2\sin^2\alpha}{c_f^2}h\,h_x +g\cos\alpha\,h_x\right).
\end{align*}
Similarily, substituting \eqref{AB-U} into
the depth-integrated continuity equation in \eqref{MSW}
and neglecting the higher-order approximations gives
\begin{align*}
	\displaystyle h_t=-\dfrac{2g\sin\alpha}{c_f}h\,h_x,
\end{align*}
which implies
\begin{align*}
	\displaystyle u^{(1)}=-\left(\dfrac{g\cos\alpha}{c_f}- \dfrac{g^2\sin^2\alpha}{c_f^3}h\right)h\,h_x.
\end{align*}
Substituting it into the depth-integrated
continuity equation, we obtain the scalar equation \eqref{SW-CE}.
\\

\subsection*{Appendix C. Sobolev inequalities in the $L^4$ and $L^\infty$ norms}
\hspace*{\fill}\\

Following the approach of Ladyzhenskaya \cite[Chapter 1, Section 1]
{Ladyzhenskaya69}, we derive the desired $L^4$ and $L^\infty$ norms
in the infinite cylinder $\Omega=\mathbb{R}\times\mathbb{T}$.
Below, we first derive the $L^4$ norm for $f\in H^1(\Omega)$. 
For fixed $y\in\mathbb{T}$, it follows  
\begin{align} \label{AC-f1}
	\sup_{x\in\mathbb{R}}|f(x, y)|^2 \le \frac{1}{2} \int_\mathbb{R} |\partial_x f^2(x, y)| dx \le \int_\mathbb{R} |f(x, y)| \cdot |f_x(x, y)| dx.
\end{align}
For fixed $x\in\mathbb{R}$, it yields 
\begin{align} \label{AC-f2}
    \begin{array}{l}
        \displaystyle \sup_{y\in\mathbb{T}}|f(x, y)|^2 \le \frac{1}{2} \int_\mathbb{T} \left| \partial_y f^2(x, y) \right| dy + \left( \int_\mathbb{T} f(x, y) dy \right)^2 \\[4mm]
        \displaystyle \qquad\qquad\qquad \le \int_\mathbb{T} |f(x, y)| \cdot |f_y(x, y)| dy + \int_\mathbb{T} |f(x, y)|^2 dy.
    \end{array}
\end{align}
Combining \eqref{AC-f1} and \eqref{AC-f2}, we obtain 
\begin{align*}
    \begin{array}{l}
        \displaystyle \|f\|^4_{L^4} = \iint |f(x, y)|^2 \cdot |f(x, y)|^2 dx dy \\[3mm]
        \displaystyle \qquad\quad\le \iint \sup_{x\in\mathbb{R}}|f(x, y)|^2 \cdot \sup_{y\in\mathbb{T}} |f(x, y)|^2 dx dy \\[3mm]
        \displaystyle \qquad\quad\le \iint |f(x, y)| \cdot |f_x(x, y)| dx dy \\[3mm]
        \displaystyle \qquad\qquad \times \left( \iint |f(x, y)| \cdot |f_y(x, y)| dx dy + \iint |f(x, y)|^2 dx dy \right) \\[3mm]
        \displaystyle \qquad\quad\le \|f\|^2 \,\|f_x\| \,\|f_y\| + \|f\|^3 \,\|f_x\| \\[3mm]
		\displaystyle \qquad\quad\le \|f\|^2 \,\|f\|^2_1,
    \end{array}
\end{align*}
which implies that 
\begin{align} \label{SL}
    \|f\|_{L^4} \le \|f\|^{1/2} \,\|f\|_1^{1/2}.
\end{align}
In the proof, we observe that the lower-order interpolation term  
arises from a nonzero average in the periodic direction.
Next, we derive the $L^\infty$ norm for $f\in H^2(\Omega)$.
Using the inequalities \eqref{AC-f2} and \eqref{AC-f1}, we have 
\begin{align*}
    \begin{array}{l}
        \displaystyle \sup_{(x,y)\in \Omega} |f(x,y)|^2 \le \sup_{x\in\mathbb{R}} \left( \sup_{y\in \mathbb{T}} |f(x,y)|^2 \right) \\[3mm]
        \displaystyle \quad\le \sup_{x\in\mathbb{R}} \left( \int_\mathbb{T} |f(x,y)| \cdot |f_y(x,y)| \, dy + \int_\mathbb{T} |f(x,y)|^2 \, dy \right) \\[4mm]
        \displaystyle \quad\le \sup_{x\in\mathbb{R}} \left( \int_\mathbb{T} |f(x,y)|^2 \, dy + \int_\mathbb{T} |f_y(x,y)|^2 \, dy \right) \\[4mm]
        \displaystyle \quad\le \int_\mathbb{T} \sup_{x\in\mathbb{R}} |f(x,y)|^2 \, dy + \int_\mathbb{T} \sup_{x\in\mathbb{R}} |f_y(x,y)|^2 \, dy \\[4mm]
        \displaystyle \quad\le \int_\mathbb{T} \int_\mathbb{R} |f(x,y)| \cdot |f_x(x,y)| \, dxdy + \int_\mathbb{T} \int_\mathbb{R} |f_y(x,y)| \cdot |f_{yx}(x,y)| \, dxdy \\[3mm]
        \displaystyle \quad\le \|f\| \, \|f_x\| + \|f_y\| \, \|f_{yx}\| ,
    \end{array}
\end{align*}
which implies
\begin{align}  \label{SL2}
    \displaystyle \|f\|_{L^\infty} \le \|f\|^{1/2} \, \|f_x\|^{1/2} + \|f_y\|^{1/2} \, \|f_{xy}\|^{1/2}.
\end{align}
In particular, we observe that the Sobolev inequality for 
the $L^\infty$ norm in the infinite cylinder coincides 
with that on the whole space (see \cite{Xin90}).
The first term in \eqref{SL2} must be kept even for functions independent of
$y$. The generic constants account for the fixed period; no sharp
coefficient-one inequality is required. The proof extends from smooth
functions to the indicated Sobolev spaces by density.
\\

\subsection*{Appendix D. Local existence and continuation criterion}\label{app:L}
\hspace*{\fill}\\

We prove Proposition \ref{prop:L} by the standard energy method 
with a parabolic regularization. We first work with 
smooth functions and justify the calculations 
by regularization at the end of the proof. The fixed translation 
in \eqref{CS} does not change any spatial Sobolev norm, so local existence 
can be proved in the original coordinate \eqref{PO}.
\\ 

\noindent $\bullet$ \textit{Energy estimates.}
For smooth solutions, assume for the moment that $h\geq m>0$ and
$\|(H,U)\|_3+\|(H_t,U_t)\|_2\leq M$. Throughout this proof, $C$ denotes a
positive constant depending on $m$, $M$ and the bounds of the smooth profile
on a fixed finite time interval. Let $\mathcal{D}=\partial_x^i\partial_y^j$
with $i+j\leq3$. Differentiating \eqref{PO}, multiplying the resulting
equations by $(g\cos\alpha/h)\mathcal{D}H$ and $\mathcal{D}U$, respectively,
and integrating over $\Omega$, we see that the principal longitudinal
coupling terms cancel:
\begin{align} \label{LxC}
	\displaystyle g\cos\alpha\iint_\Omega\left(\mathcal{D}H\mathcal{D}U_x+\mathcal{D}U\mathcal{D}H_x\right)\,dx\,dy=0.
\end{align}
The mass diffusion yields the positive term $(g\cos\alpha)^2/c_f$ times
$\iint_\Omega h|\mathcal{D}H_y|^2\,dx\,dy$.
In the velocity equation, the highest-order terms arising from $hH_yU_y$ are
estimated, for any $\eta>0$, by
\begin{align*}
	\displaystyle &\left|\frac{g\cos\alpha}{c_f}\iint_\Omega hU_y\mathcal{D}H_y\mathcal{D}U\,dx\,dy\right|\leq\eta\|H_y\|_3^2+C_\eta\|U\|_3^2,\\[3mm]
	\displaystyle &\frac{g\cos\alpha}{c_f}\iint_\Omega hH_y\mathcal{D}U_y\mathcal{D}U\,dx\,dy
	=-\frac{g\cos\alpha}{2c_f}\iint_\Omega(hH_y)_y|\mathcal{D}U|^2\,dx\,dy.
\end{align*}
The latter integral is controlled by Young's inequality and
$\|H_{yy}\|_{L^\infty}\leq C\|H_y\|_3$. Estimating the other terms by the
Leibniz rule and \eqref{SL}-\eqref{SL2}, and summing over $i+j\leq3$, we
obtain for sufficiently small $\eta$
\begin{align} \label{LxB}
	\displaystyle \frac{d}{dt}\sum_{i+j\leq3}\iint_\Omega\left(\frac{g\cos\alpha}{h}|\mathcal{D}H|^2+|\mathcal{D}U|^2\right)\,dx\,dy+C^{-1}\|H_y\|_3^2\leq C(1+\|(H,U)\|_3^2).
\end{align}

Next, to obtain the estimates for $(H_t,U_t)$, we differentiate \eqref{PO}
with respect to $t$ and proceed as above for
$\mathcal{D}=\partial_x^i\partial_y^j$ with $i+j\leq2$. In particular, the
term $hU_yH_{ty}$ in the differentiated velocity equation is controlled by
the dissipation of $H_{ty}$, while the commutator involving $\nabla^2(hH_y)$
is estimated as
\begin{align*}
	\displaystyle \|\nabla^2(hH_y)\|_{L^4}\|\nabla U_t\|_{L^4}\|\nabla^2U_t\|
	\leq C\|H_y\|_3\|U_t\|_2^2\leq\eta\|H_y\|_3^2+C_\eta\|U_t\|_2^2.
\end{align*}
The term $\partial_y(2hh_tH_y)$ in the differentiated mass equation is
estimated after integration by parts in $y$. Combining the resultant
estimate with a sufficiently large fixed multiple of \eqref{LxB} gives
\begin{align} \label{LCB}
	\begin{array}{l}
		\displaystyle \frac{d}{dt}\left[k\sum_{i+j\leq3}\iint_\Omega\left(\frac{g\cos\alpha}{h}|\partial_x^i\partial_y^jH|^2+|\partial_x^i\partial_y^jU|^2\right)\,dx\,dy\right.\\[3mm]
		\displaystyle \qquad\left.+\sum_{i+j\leq2}\iint_\Omega\left(\frac{g\cos\alpha}{h}|\partial_x^i\partial_y^jH_t|^2+|\partial_x^i\partial_y^jU_t|^2\right)\,dx\,dy\right]\\[3mm]
		\displaystyle \qquad+C^{-1}\left(\|H_y\|_3^2+\|H_{ty}\|_2^2\right)\leq C\left(1+\|(H,U)\|_3^2+\|(H_t,U_t)\|_2^2\right),
	\end{array}
\end{align}
where $k>0$ is a fixed constant. The important point is that neither the
spatial nor the time-differentiated estimate requires a fourth spatial
derivative of $U$.
\\ 

\noindent $\bullet$ \textit{Additional transverse regularity.}
By the mass equation in \eqref{PO},
\begin{align} \label{LHR}
	\displaystyle \frac{g\cos\alpha}{c_f}h^2H_{yy}=H_t+uH_x+hU_x+u_x^\gamma H+h_x^\gamma U-\frac{2g\cos\alpha}{c_f}hH_y^2.
\end{align}
The positivity of $h$ and the Sobolev product estimates yield
\begin{align} \label{LHB}
	\displaystyle \|H_{yy}\|_2\leq C\left(\|H_t\|_2+\|(H,U)\|_3+\|(H,U)\|_3^2\right).
\end{align}
Conversely, \eqref{LHR} controls $\|\partial_t H_0\|_2$ in terms of
$\|(H_0,U_0)\|_3$ and $\|\partial_y^2 H_0\|_2$, and the momentum equation in
\eqref{PO} gives $\partial_t U_0\in H^2$. Thus the initial regularity
required by \eqref{LCB} follows from the assumptions of Proposition
\ref{prop:L}.
\\ 

\noindent $\bullet$ \textit{Local existence and continuation criterion.}
Adding artificial viscosity $\mu\Delta(H,U)$ to \eqref{PO} 
and mollifying the initial perturbation at scale $\sqrt{\mu}$, 
we obtain smooth approximate solutions by the standard parabolic theory. 
With this choice of mollification scale, the artificial-viscosity terms 
in the initial time derivatives tend to zero in $H^2$. The estimates 
\eqref{LxB} and \eqref{LCB} hold uniformly in $\mu$, 
since the additional viscosity terms are dissipative up 
to lower-order terms estimated by the same energy. 
Gronwall's inequality and the bound on $\|h_t\|_{L^\infty}$ 
then close the above bounds on a common time interval $[0,T]$, 
with $h$ uniformly positive.

For the regularized mass equation the left-hand side of \eqref{LHR} 
contains the additional term $\mu\Delta H$. Testing its derivatives 
of order at most two with the corresponding derivatives of $H_{yy}$ 
gives the same bound \eqref{LHB} uniformly in $\mu$: indeed,
\begin{align*}
	\displaystyle \iint_\Omega\mathcal{D}\Delta H\mathcal{D}H_{yy}\,dx\,dy=\|\mathcal{D}H_{xy}\|^2+\|\mathcal{D}H_{yy}\|^2\geq0.
\end{align*}
The commutators with $h^2$ are bounded successively at orders zero, 
one and two using the spatial energy and the estimates of the lower 
transverse derivatives.

By weak compactness and strong local compactness, a subsequence 
converges to a solution of \eqref{PO}. The difference estimate 
at order two, obtained by the same symmetrization 
and transverse dissipation, yields uniqueness by 
Gronwall's inequality. Strong continuity in the spatial 
and time-derivative energy spaces follows from weak continuity 
and the corresponding energy identities, justified by spatial 
mollification. Equation \eqref{LHR} then gives 
$H_{yy}\in C([0,T];H^2(\Omega))$. Returning to the 
shifted coordinates, we obtain \eqref{LS}.

Finally, if $h$ is bounded away from zero and 
$\|(H,U)\|_3+\|\nabla^2H_{yy}\|$ remains bounded, 
the perturbation equations also bound $\|(H_t,U_t)\|_2$. 
The local existence time is therefore bounded below uniformly 
for data at times approaching a finite endpoint. This, 
together with uniqueness, yields the continuation criterion. 
Notice that the strict subcharacteristic condition is not required 
for local existence.
\\

\noindent


\begin{thebibliography}{999}
	\bibitem{Bouchut04}
	Bouchut, F. (2004). A reduced stability condition for nonlinear relaxation to conservation laws. J. Hyperbolic Differ. Equ., 1, 149-170.

	\bibitem{Brutsaert05}
	Brutsaert, W. (2005). Hydrology: An Introduction. Cambridge University Press.

	\bibitem{Chen07}
	Chen, G.Q., Chen, J. (2007). Stability of rarefaction waves and vacuum states for the multidimensional Euler equations. J. Hyperbolic Differ. Equ., 4, 105-122.

	\bibitem{Chen94}
	Chen, G.Q., Levermore, C.D., Liu, T.P. (1994). Hyperbolic conservation laws with stiff relaxation terms and entropy. Commun. Pure Appl. Math., 47, 787-830.

	\bibitem{Ha02}
	Ha, S.Y., Yu, S.H. (2002). Wave front tracing and asymptotic stability of planar travelling waves for a two-dimensional shallow river model. J. Differ. Equ., 186, 230-258.

	\bibitem{Hsiao92}
	Hsiao, L., Liu, T.P. (1992). Convergence to nonlinear diffusion waves for solutions of a system of hyperbolic conservation laws with damping. Commun. Math. Phys., 143, 599-605.

	\bibitem{Lax57}
	Lax, P.D. (1957). Hyperbolic systems of conservation laws II. Commun. Pure Appl. Math., 10, 537-566.

	\bibitem{Ladyzhenskaya68}
	Ladyzhenskaya, O.A., Solonnikov, V.A., Ural'tseva, N.N., (1968). Linear and Quasi-Linear Equations of Parabolic Type, Translations of Mathematical Monographs, Vol. 23, American Mathematical Society.

	\bibitem{Ladyzhenskaya69}
	Ladyzhenskaya, O.A. (1969). The mathematical theory of viscous incompressible flow (2nd ed., rev. and enl.). Gordon and Breach.

	\bibitem{Li18}
	Li, L.A., Wang, Y. (2018). Stability of planar rarefaction wave to two-dimensional compressible Navier-Stokes equations. SIAM J. Math. Anal., 50, 4937-4963.

	\bibitem{Li18-2}
	Li, L.A., Wang, T., Wang, Y. (2018). Stability of planar rarefaction wave to 3D full compressible Navier-Stokes equations. Arch. Ration. Mech. Anal., 230, 911-937.

	\bibitem{Liu75}
	Liu, T.P. (1975). The Riemann problem for general systems of conservation laws, J. Differ. Equ., 18, 218-234.

	\bibitem{Liu77}
	Liu, T.P. (1977). Linear and nonlinear large-time behavior of solutions of general systems of hyperbolic conservation laws, Commun. Pure Appl. Math., 30, 767-796.

	\bibitem{Liu87}
	Liu, T.P. (1987). Hyperbolic conservation laws with relaxation. Commun. Math. Phys., 108, 153-175.

	\bibitem{Luo97}
	Luo, T. (1997). Asymptotic stability of planar rarefaction waves for the relaxation approximation of conservation laws in several space dimensions. J. Differ. Equ., 133, 255-279.

	\bibitem{Matsumura86}
	Matsumura, A., Nishihara, K. (1986). Asymptotics toward the rarefaction waves of the solutions of a one-dimensional model system for compressible viscous gas. Jpn. J. Appl. Math., 3, 1-13.

	\bibitem{Matsumura92}
	Matsumura, A., Nishihara, K. (1992). Global stability of the rarefaction wave of a one-dimensional model system for compressible viscous gas. Commun. Math. Phys., 144, 325-335.

	\bibitem{Mascia15}
	Mascia, C. (2015). Twenty-eight years with ''Hyperbolic conservation laws with relaxation''. Acta Math. Sci. Ser. B (Engl. Ed.), 35, 807-831.

	\bibitem{Mei10}
	Mei, M. (2010). Best asymptotic profile for hyperbolic $p$-system with damping. SIAM J. Math. Anal., 42, 1-23.

	\bibitem{Nirenberg59}
	Nirenberg, L. (1959). On elliptic partial differential equations. Ann. Sc. Norm. Super. Pisa, Sci. Fis. Mat., 13, 115-162.

	\bibitem{Nirenberg66}
	Nirenberg, L. (1966). An extended interpolation inequality. Ann. Sc. Norm. Super. Pisa, Sci. Fis. Mat., 20, 733-737.

	\bibitem{Nishihara96}
	Nishihara, K. (1996). Convergence rates to nonlinear diffusion waves for solutions of system of hyperbolic conservation laws with damping. J. Differ. Equ., 131, 171-188.

	\bibitem{Nishihara00}
	Nishihara, K., Wang, W., Yang, T. (2000). $L^p$-convergence rate to nonlinear diffusion waves for $p$-system with damping. J. Differ. Equ., 161, 191-218.

	\bibitem{Nishikawa00}
	Nishikawa, M., Nishihara, K. (2000). Asymptotics toward the planar rarefaction wave for viscous conservation law in two space dimensions. Trans. Amer. Math. Soc., 352, 1203-1215.

	\bibitem{Solem15}
	Solem, S., Aursand, P., Fl$\mathring{\mathrm{a}}$tten, T. (2015). Wave dynamics of linear hyperbolic relaxation systems. J. Hyperbolic Differ. Equ., 12, 655-670.

	\bibitem{Stoker57}
	Stoker, J.J. (1957). Water Waves, Interscience Publishers.

	\bibitem{Vreugdenhil94}
	Vreugdenhil, C.B. (1994). Numerical methods for shallow-water flow (Vol. 13). Kluwer Academic Publishers.

	\bibitem{Whitham74}
	Whitham, G.B. (1974). Linear and nonlinear waves. Wiley.

	\bibitem{Xin90}
	Xin, Z.P. (1990). Asymptotic stability of planar rarefaction waves for viscous conservation laws in several dimensions. Trans. Amer. Math. Soc., 319, 805-820.

	\bibitem{Zhao00}
	Zhao, H. (2000). Nonlinear stability of strong planar rarefaction waves for the relaxation approximation of conservation laws in several space dimensions. J. Differ. Equ., 163, 198-222.

	\bibitem{Zhao01}
	Zhao, H. (2001). Convergence to strong nonlinear diffusion waves for solutions of $p$-system with damping. J. Differ. Equ., 174, 200-236.

	\bibitem{Zou12}
	Zou, Q., Zhao, H., Wang, T. (2012). The Jin-Xin relaxation approximation of scalar conservation laws in several dimensions with large initial perturbation. J. Differ. Equ., 253, 563-603.

\end{thebibliography}
\end{document}